\documentclass[reqno]{amsart}
\usepackage{amssymb,amsmath,graphicx,mathrsfs,bm,cite}
\usepackage[margin=1.23in]{geometry}
\usepackage{enumitem}
\usepackage{comment}
\usepackage{float}
\usepackage{xcolor}
\usepackage[hidelinks]{hyperref}
\usepackage{tikz}
\usetikzlibrary{arrows.meta}
\usepackage{sansmath}
\makeatletter
\newcommand{\figurestyle}{%
  \sffamily\sansmath
  \renewcommand{\@captionfont}{\normalfont\normalsize\unsansmath}%
  \renewcommand{\@captionheadfont}{\mdseries}%
}
\makeatother

\allowdisplaybreaks[1]
\numberwithin{equation}{section}
\newtheorem{theorem}{Theorem}[section]
\newtheorem{corollary}[theorem]{Corollary}
\newtheorem{lemma}[theorem]{Lemma}
\newtheorem{prop}[theorem]{Proposition}

\theoremstyle{definition}
\newtheorem{remark}[theorem]{Remark}

\newcommand{\R}{\mathbb R}

\newcommand{\eps}{\varepsilon}
\newcommand{\kap}{\varkappa_{p,n}}

\newcommand{\dd}{\,\mathrm d}
\newcommand{\osc}{\operatorname{osc}}
\newcommand{\dist}{\operatorname{dist}}
\newcommand{\tr}{\operatorname{tr}}
\newcommand{\Div}{\operatorname{div}}

\DeclareMathOperator{\sgn}{sgn}
\begin{document}

\title[Gradient asymptotics and peak selection]{Sharp gradient asymptotics and peak selection for~the~Finsler $p$-Laplacian}

\author[H.G. Li]{Haigang Li$^{*}$}
\address[H.G. Li]{School of Mathematical Sciences, Beijing Normal University, Laboratory of Mathematics and Complex Systems, Ministry of Education, Beijing 100875, China.} \email{hgli@bnu.edu.cn} \thanks{$^{*}$Corresponding author.}

\author[P.F. Li]{Pengfei Li}
\address[P.F. Li]{School of Mathematical Sciences, Beijing Normal University, Laboratory of Mathematics and Complex Systems, Ministry of Education, Beijing 100875, China.} \email{lipf@mail.bnu.edu.cn}

\author[P.H. Zhang]{Peihao Zhang}
\address[P.H. Zhang]{School of Mathematics and Statistics, Henan University, Kaifeng 475004, China.} \email{phzhang@henu.edu.cn}

\date{}

\begin{abstract}
We study the Finsler $p$-Laplacian in the gap between two nearly touching convex perfect conductors with nondegenerate quadratic contact. For every $p>1$, interpolation along the Legendre direction yields an expansion of the full gradient with a uniformly bounded remainder. In the blow-up regime, we derive the first curvature correction to the gradient on the scale of the gap width $\eps$ in the dual norm. This correction allows us to locate every maximizer of $H(\nabla u)$ and $|\nabla u|$ on its face with an error of $o(\eps)$. The two peaks can occur on opposite faces. The affine voltage $\varphi(x)=x_n$ produces blow-up for every $p>1$ without geometric symmetry assumptions. For $n\ge3$ and oblique flux, we construct fixed ellipsoids with any prescribed limiting threshold $p_*>1$ for the Euclidean peak to switch faces under this voltage.
\end{abstract}
\maketitle

\section{Introduction}
\subsection{Geometric background and problem formulation}
As two perfect conductors approach contact, the field in the gap can diverge even as the potential difference tends to zero and the energy stays bounded. Early motivation came from the computations of Babu\v{s}ka, Andersson, Smith, and Levin~\cite{basl} on stresses in fiber composites. For the Finsler $p$-Laplacian, the flux at the contact normal is generally oblique, so vertical interpolation can give an unbounded gradient error.

For two Wulff inclusions, Ciraolo and Sciammetta~\cite{ga1,ga} obtained two-sided estimates for the maximal field for $p=2$ and $1<p\le n$, respectively. They asked in~\cite{ga1}, following Theorem~1.1, for a sharp characterization of the leading term. For convex inclusions with nondegenerate quadratic contact, Theorem~\ref{main} gives a full gradient expansion with a uniformly bounded remainder for every $p>1$ and determines the leading asymptotics of the potential difference. Corollary~\ref{maxg} then yields the leading coefficients of both the Finsler and Euclidean maxima in every dimension. Since the leading peak value of each field is the same on both faces, we compute the first curvature correction in Theorem~\ref{peak}. This correction explains the separation of the two peaks and the change of face in Corollary~\ref{peakexample}.

Let $H$ be an even norm on $\R^n$, $n\ge2$, with $H\in C^3(\R^n\setminus\{0\})$. Assume that there are constants $0<\lambda\le\Lambda$ such that
\begin{equation}\label{Hass}
\lambda|\zeta|^2\le D^2\bigl(\tfrac{H^2}{2}\bigr)(\xi)[\zeta,\zeta]\le\Lambda|\zeta|^2, \quad \xi\ne0,\quad \zeta\in\R^n.
\end{equation}
For $p>1$, define the flux and the dual norm by
\begin{equation}\label{Adef}
\mathcal A_H(\xi)=H(\xi)^{p-1}\nabla H(\xi)\quad(\xi\ne0), \qquad \mathcal A_H(0)=0, \qquad H^\circ(z)=\sup_{H(\xi)\le1}z\cdot\xi.
\end{equation}
The energy density is $H(\xi)^p/p$. For $\nu\ne0$, the Wulff shape $\mathcal W_H=\{x:H^\circ(x)\le1\}$ has outward normal $\nu$ at $\nabla H(\nu)$ by duality. For $1<p<n$, Ciraolo, Figalli, and Roncoroni \cite{cfr} classified positive $\mathcal D^{1,p}$ solutions of the critical anisotropic Neumann problem in convex cones and identified their Wulff-symmetric profiles. They also used optimal transport to prove sharp weighted anisotropic Sobolev inequalities in cones and characterize the extremals.

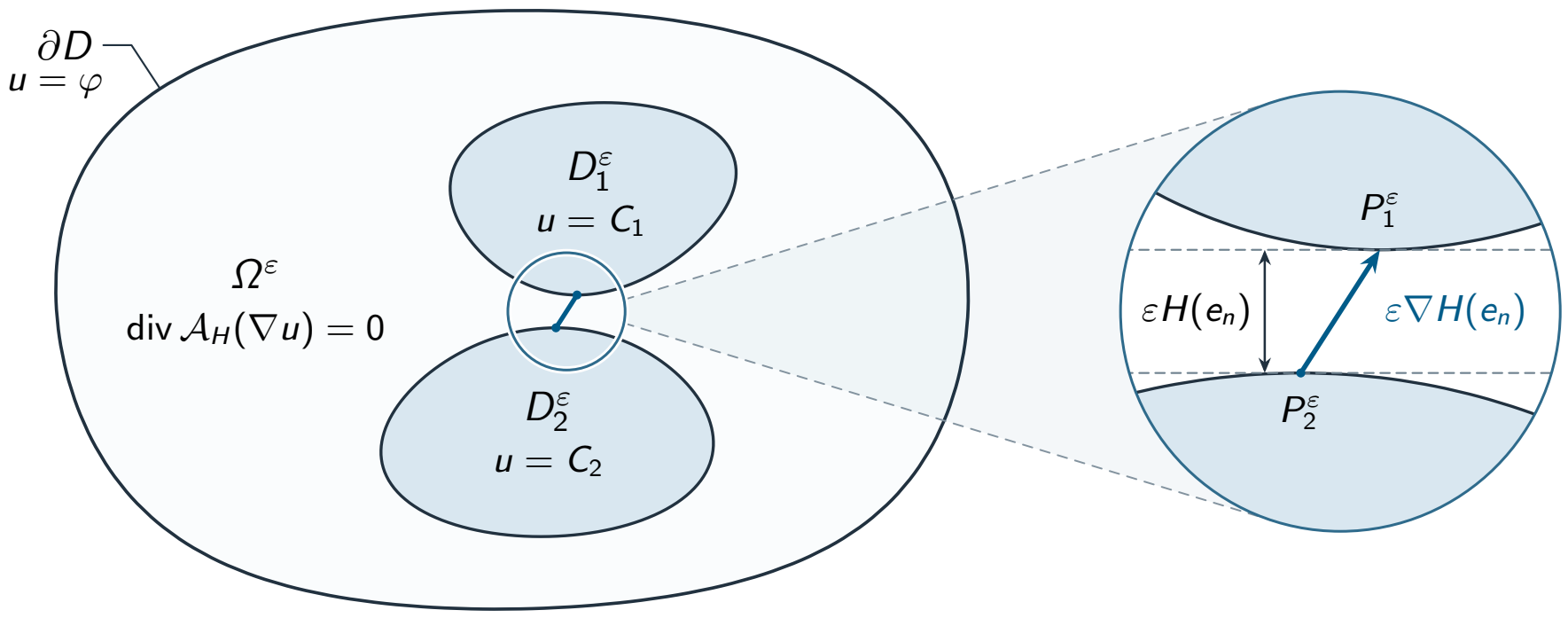
\begin{figure}[htbp]
\centering
\figurestyle
\scalebox{0.875}{%
\begin{tikzpicture}[x=1cm,y=1cm,line cap=round,line join=round,
    every node/.style={inner sep=1pt},font=\normalsize]
  \definecolor{edge}{RGB}{33,49,63}
  \definecolor{metal}{RGB}{217,231,240}
  \definecolor{guide}{RGB}{111,130,143}
  \definecolor{finsler}{RGB}{0,91,137}
  \tikzset{body/.style={draw=edge,fill=metal,line width=.72pt},
    tangent/.style={draw=guide,line width=.46pt,dash pattern=on 2.3pt off 1.6pt},
    lens/.style={draw=finsler!58!guide,line width=.65pt}}
  % The common support lines are horizontal at the translated contact points.
  \def\inclusions{%
    \path[body] plot[smooth cycle,domain=0:355,samples=72,variable=\t]
      ({.09+1.19*cos(\t)*(1+.21*sin(\t))+.115*(1+sin(\t))},
       {.14+.82*(1+sin(\t))});
    \path[body] plot[smooth cycle,domain=0:355,samples=72,variable=\t]
      ({-.09+1.4*cos(\t)*(1-.155*sin(\t))-.065*(1-sin(\t))},
       {-.14-.89*(1-sin(\t))});}
  \draw[edge,fill=finsler!2,line width=.79pt] plot[smooth cycle,domain=0:354,samples=60,variable=\t]
    ({3.99*cos(\t)+.135*sin(2*\t)-.115*cos(3*\t)-.16*sin(\t)-.45},
     {2.64*sin(\t)+.092*sin(3*\t)-.057*cos(2*\t)+.12*cos(\t)-.043});
  \inclusions
  \node at (.205,1.20) {$D_1^\eps$};
  \node[font=\small] at (.205,.775) {$u=C_1$};
  \node at (-.155,-.85) {$D_2^\eps$};
  \node[font=\small] at (-.155,-1.275) {$u=C_2$};
  \node[font=\normalsize] at (-2.65,.32) {$\Omega^\eps$};
  \node[font=\small] at (-2.65,-.16) {$\Div\mathcal A_H(\nabla u)=0$};
  \draw[edge,line width=.46pt] (-3.95,2.27)--(-3.71,2.27)--(-3.466,1.8986);
  \node[anchor=east] at (-3.99,2.27) {$\partial D$};
  \node[anchor=east,font=\small] at (-3.91,1.92) {$u=\varphi$};
  % The guide lines leave the detail circle through the matrix.
  \def\zoomx{6.60}
  \def\zoomr{2.5}
  \fill[finsler,opacity=.046] (.4899,.10)--(6.054,1.79374)--(6.054,-1.79374)--(.4899,-.10)--cycle;
  \foreach \s in {-1,1}
    \draw[guide!86,line width=.42pt,dash pattern=on 2.4pt off 2pt]
       (.4899,.10*\s)--(6.054,1.79374*\s);
  \draw[white,line width=1.85pt] (0,0) circle[radius=.5];
  \draw[lens] (0,0) circle[radius=.5];
  \draw[finsler,line width=1.12pt] (-.09,-.14)--(.09,.14);
  \foreach \s in {-1,1} \fill[finsler] (.09*\s,.14*\s) circle[radius=1.08pt];
  \begin{scope}[xshift=\zoomx cm,scale=.75,every node/.append style={font=\small}]
    \fill[white] (0,0) circle[radius=\zoomr];
    \begin{scope}
      \clip (0,0) circle[radius=\zoomr];
      \begin{scope}[scale=5]
        \inclusions
      \end{scope}
      \draw[tangent] (-2.47,.70)--(2.47,.70);
      \draw[tangent] (-2.47,-.70)--(2.47,-.70);
    \end{scope}
    \draw[lens] (0,0) circle[radius=\zoomr];
    \coordinate (lower) at (-.45,-.70);
    \coordinate (upper) at (.45,.70);
    \draw[edge,line width=.55pt,{Stealth[length=3.7pt,width=3pt]}-{Stealth[length=3.7pt,width=3pt]}]
       (-.86,-.70)--(-.86,.70);
    \node[anchor=east] at (-.95,0) {$\eps H(e_n)$};
    \draw[finsler,line width=1.18pt,-{Stealth[length=5.5pt,width=4.3pt]}] (lower)--(upper);
    \fill[finsler] (lower) circle[radius=1.45pt];
    \node[anchor=west,text=finsler] at (.45,0) {$\eps\nabla H(e_n)$};
    \node at (.45,1.15) {$P_1^\eps$};
    \node at (-.45,-1.15) {$P_2^\eps$};
  \end{scope}
\end{tikzpicture}%
}
\caption{The gap between the translated contact points $P_i^\eps=(-1)^{i+1}\tfrac{\eps}{2}\nabla H(e_n)$.}
\label{geom}
\end{figure}

Let $D$ be a bounded domain with $C^{2,\gamma}$ boundary, $0<\gamma<1$. Let $D_1^0,D_2^0\Subset D$ be convex $C^{2,\gamma}$ domains such that
\[
\overline{D_1^0}\cap\overline{D_2^0}=\{0\}, \qquad D_1^0\subset\{x_n>0\}, \qquad D_2^0\subset\{x_n<0\}.
\]
Near the origin, their facing boundaries are $x_n=h_1^0(x')$ and $x_n=-h_2^0(x')$, where $x=(x',x_n)$ and
\begin{equation}\label{h1h14}
h_i^0(0)=0,\qquad Dh_i^0(0)=0,\qquad \mathsf{G}:=D^2(h_1^0+h_2^0)(0)>0.
\end{equation}
For small $\eps>0$ we separate the inclusions along the Legendre direction shown in Figure~\ref{geom}, setting
\begin{equation}\label{fam}
D_1^\eps=D_1^0+\frac\eps2\nabla H(e_n),\qquad D_2^\eps=D_2^0-\frac\eps2\nabla H(e_n),\qquad \Omega^\eps=D\setminus\overline{D_1^\eps\cup D_2^\eps}.
\end{equation}
Since $H^\circ(z)\ge z_n/H(e_n)$ by \eqref{Adef}, with equality at $z=\nabla H(e_n)$, we have $\dist_{H^\circ}(D_1^\eps,D_2^\eps)=\eps$. The inclusions stay uniformly away from $\partial D$. Write $D_i=D_i^\eps$ and $\Omega=\Omega^\eps$.

For $\varphi\in C^2(\partial D)$, the potential satisfies
\begin{equation}\label{prob}
\begin{cases}
\Div\mathcal A_H(\nabla u)=0&\text{in }\Omega,\\[1mm]
u=C_i&\text{on }\partial D_i,\quad i=1,2,\\[1mm]
\displaystyle\int_{\partial D_i}\mathcal A_H(\nabla u)\cdot\nu\dd S=0,
&i=1,2,\\[1mm]
u=\varphi&\text{on }\partial D.
\end{cases}
\end{equation}
Here $\nu$ points into the matrix, and we take boundary gradients from the matrix side. The extension $u_\eps$ of $u$ by $C_i$ in $D_i$ uniquely minimizes $\frac1p\int_D H(\nabla w)^p\,dx$ over $w\in W^{1,p}(D)$ with trace $\varphi$ and an unspecified constant value on each inclusion.

For the Laplace equation, Ammari, Kang, and Lim~\cite{akl} obtained gradient estimates for two disks. The refinement in~\cite{aklll} gives the optimal dependence on the gap and the conductivity contrast. Bao, Li, and Yin~\cite{bly1} proved sharp bounds for strictly convex inclusions. Bonnetier and Triki related gradient blow-up for two disks to the Neumann--Poincar\'e spectrum~\cite{bt12} and showed how the order of contact affects eigenvalue asymptotics for planar inclusions~\cite{bt13}. Ammari, Ciraolo, Kang, Lee, and Yun~\cite{ackly} described the planar singularity by a single-layer potential. Kang, Lim, and Yun~\cite{kly,kly2} derived explicit asymptotics for disks and equal spheres. In the plane, Kang, Lee, and Yun~\cite{kly15} identified the limiting stress concentration factor with the flux through one inclusion at contact. Li, Li, and Yang~\cite{lly} and Li~\cite{l} separated the local profile from the global amplitude for general inclusions.

For the isotropic $p$-Laplacian, Gorb and Novikov~\cite{gn} studied gradient blow-up between two balls in dimensions two and three. At quadratic contact, Dong, Yang, and Zhu~\cite{DYZ} showed that finite energy forces a common potential precisely for $p\ge(n+1)/2$. Li, Zhang, and Zhou~\cite{LZZ} obtained a full gradient expansion with bounded remainder. Dong and Xu~\cite{DX} proved uniform gradient bounds at partially flat contacts and sharp estimates for gaps comparable to $\eps+|x'|^{1+\gamma}$ with $C^{1,\gamma}$ faces.

\subsection{Main results}

To interpolate along the flux direction $\nabla H(e_n)$, set
\begin{equation}\label{shear}
c_H=H(e_n),\qquad b=\frac{\nabla_{\xi'}H(e_n)}{c_H},\qquad T=\begin{pmatrix}I_{n-1}&-b\\0&1\end{pmatrix}, \qquad y=Tx.
\end{equation}
Then $T\nabla H(e_n)=c_He_n$. Write the facing boundaries of $TD_1^0$ and $TD_2^0$ as $y_n=h_1(y')$ and $y_n=-h_2(y')$, respectively. By Lemma~\ref{shgeo}, the $C^{2,\gamma}$ graphs satisfy, for some $\kappa>0$,
\begin{equation}\label{h12}
h_i(0')=0,\qquad \nabla h_i(0')=0,\qquad (h_1+h_2)(y')\ge\kappa|y'|^2,\qquad D^2(h_1+h_2)(0^{\prime})=\mathsf{G}>0.
\end{equation}
For a sufficiently small fixed $R>0$, define the gap function
\[
\delta(y')=c_H\eps+h_1(y')+h_2(y'), \qquad |y'|\le2R.
\]
The neck in the original coordinates is
\[
\Omega_R=T^{-1}\left\{y:|y'|<R,\ -\frac{c_H\eps}{2}-h_2(y')<y_n< \frac{c_H\eps}{2}+h_1(y')\right\}.
\]
Linear interpolation from $0$ on the lower face to $1$ on the upper face gives
\begin{equation}\label{prof}
v(x)=\widehat v(Tx),\qquad \widehat v(y)=\frac{y_n+\frac{c_H\eps}{2}+h_2(y')}{\delta(y')}.
\end{equation}

Let $p_c=(n+1)/2$. For the energy minimizer $u_0$ at contact, set
\begin{equation}\label{def_F}
U_i=u_0|_{D_i^0}\quad(i=1,2),\qquad \mathsf{F}_{0}=\int_{\partial D_1^0}\mathcal A_H(\nabla u_0)\cdot\nu\,\dd S\quad(p\ge p_c),
\end{equation}
with the normal and trace conventions of \eqref{prob}. For $p\ge p_c$, finite energy forces $U_1=U_2$ and the total flux through the pair vanishes. For $1<p<p_c$, the potentials may differ and each flux vanishes separately. We prove these assertions and convergence to $u_0$ in Section~\ref{sec3}. Set
\[
\kap(\eps)=
\begin{cases}
\eps^{\frac{p-p_c}{p-1}},&p>p_c,\\[1mm]
|\log\eps|^{-\frac1{p-1}},&p=p_c,\\[1mm]
1,&1<p<p_c,
\end{cases}
\qquad
K_{p,n}=\frac{1}{(2\pi)^{(n-1)/2}}
\begin{cases}
\dfrac{\Gamma(p-1)}{\Gamma(p-p_c)},&p>p_c,\\[3mm]
\Gamma\bigl(\tfrac{n-1}{2}\bigr),&p=p_c,
\end{cases}
\]
where $\Gamma$ denotes the Gamma function.

\begin{theorem}\label{main}
Assume \eqref{Hass}, \eqref{h1h14}, and \eqref{fam}, and let $u$ solve \eqref{prob}. For the profile $v$ in \eqref{prof}, set $E=u-C_2-(C_1-C_2)v$. There exist constants $C>0$ and $\theta\in(0,1)$, independent of $\eps$, such that
\[
\begin{gathered}
\nabla u=(C_1-C_2)\nabla v+\nabla E\quad\text{in }\Omega_R,\qquad
\|\nabla E\|_{L^\infty(\Omega_R)}\le C,\\
|\nabla E(x)|\le C|C_1-C_2|\quad\text{for }x\in\Omega_R\text{ with }\delta((Tx)')\le\theta|C_1-C_2|.
\end{gathered}
\]
The potential difference satisfies
\begin{equation}\label{dasy}
C_1-C_2=
\begin{cases}
\kap(\eps)\big(\mathsf A_{\mathsf F_0}+o(1)\big),&p\ge p_c,\\
U_1-U_2+o(1),&1<p<p_c,
\end{cases}
\end{equation}
where, for $\mathsf F_0$ as in \eqref{def_F} and $\sgn(0)=0$,
\[
\mathsf A_{\mathsf F_0}
=\sgn(\mathsf F_0)\left(\frac{K_{p,n}\sqrt{\det\mathsf G}}{H(e_n)^{(n+1)/2}}\,|\mathsf F_0|\right)^{1/(p-1)}.
\]
\end{theorem}

Throughout the paper, $C$ denotes a positive constant independent of $\eps$. It may depend on $n,p,\gamma,\lambda,\Lambda$, the $C^3$ norm of $H$ on the unit sphere, the fixed domains and their $C^{2,\gamma}$ bounds, the positive lower bound for $\mathsf{G}$, and $\|\varphi\|_{C^2(\partial D)}$.

\begin{corollary}\label{maxg}
Under the hypotheses of Theorem~\ref{main},
\begin{equation}\label{maxid}
\|H(\nabla u)\|_{L^\infty(\Omega)} =\frac{|C_1-C_2|}{\eps}+O(1),\qquad \|\nabla u\|_{L^\infty(\Omega)} =\frac{|C_1-C_2|}{H(e_n)\eps}+O(1).
\end{equation}
In particular,
\[
\|H(\nabla u)\|_{L^\infty(\Omega)}=
\begin{cases}
(|\mathsf{A}_{\mathsf{F}_{0}}|+o(1))\eps^{-\frac{n-1}{2(p-1)}},&p>p_c,\\[1mm]
(|\mathsf{A}_{\mathsf{F}_{0}}|+o(1))\eps^{-1}|\log\eps|^{-1/(p-1)},&p=p_c,\\[1mm]
(|U_1-U_2|+o(1))\eps^{-1},&1<p<p_c.
\end{cases}
\]
\end{corollary}

At contact, $|y'|^{2(1-p)}$ is locally integrable in $\R^{n-1}$ precisely for $p<p_c$. For $p\ge p_c$ the local factors in \eqref{dasy} depend only on the normal cost $H(e_n)$ and the relative curvature $\mathsf G$. The signed flux $\mathsf F_0$ also depends on the outer data and on the geometry away from the gap. For $p<p_c$ the corresponding global quantity is the difference $U_1-U_2$.

The leading terms in \eqref{maxid} cannot distinguish the faces, since $\nabla v=e_n/(c_H\eps)$ at both points $\pm\eps\nabla H(e_n)/2$. The first correction depends on the individual contact Hessians. Set
\[
\mathsf G_i=D^2h_i^0(0)=D^2h_i(0),\qquad \mathsf L=D^2_{\xi'\xi'}H(e_n).
\]
The equality of the Hessians follows from Lemma~\ref{shgeo}. Let $\nu_i$ be the outward unit normal to $D_i^0$. We use the unnormalized anisotropic mean curvature, with the sign chosen to be nonnegative on convex surfaces. At contact,
\[
\mathcal H_i=\Div_{\partial D_i^0}\big(\nabla H(\nu_i)\big)(0) =\tr(\mathsf L\mathsf G_i).
\]
Indeed, $D_\tau\nu_i(0)=(\mathsf G_i\tau,0)$ for $\tau\in\R^{n-1}$ on both faces, and $D^2H(-e_n)=D^2H(e_n)$. The matrix $\mathsf L$ is positive definite. In fact $D^2H(e_n)e_n=0$ by homogeneity, and for $z\ne0$ the vector $\zeta=(z,-b\cdot z)$ is orthogonal to $\nabla H(e_n)$, so $c_H z^{\mathsf T}\mathsf Lz=D^2(H^2/2)(e_n)[\zeta,\zeta]>0$ by \eqref{Hass}. For $i=1,2$, set
\begin{equation}\label{peakcoef}
k_i=\frac{\mathcal H_i}{p-1},\quad a_i=\frac{2k_i-k_{3-i}}6,\quad m_i=\frac{a_i}{c_H}+\frac12 b^{\mathsf T}\mathsf G_i\mathsf G^{-1}\mathsf G_i b,\quad w_i=(-1)^{i+1}c_H\mathsf G^{-1}\mathsf G_i b.
\end{equation}

\begin{theorem}\leavevmode\label{peak}%
Under the hypotheses of Theorem~\ref{main}, suppose that $|C_1-C_2|/\eps\to\infty$. Then
\begin{equation}\label{peakexp}
\frac{\|H(\nabla u)\|_{L^\infty(\Omega)}}{|C_1-C_2|} =\frac1\eps+\max_{i=1,2}a_i+O(\eps^\gamma),\qquad \frac{\|\nabla u\|_{L^\infty(\Omega)}}{|C_1-C_2|} =\frac1{c_H\eps}+\max_{i=1,2}m_i+O(\eps^\gamma).
\end{equation}
On each $\partial D_i^\eps$, the expansions \eqref{peakexp} hold with $a_i$ and $m_i$ in place of $\max_j a_j$ and $\max_j m_j$, respectively. We take traces from the matrix side. For all sufficiently small $\eps$, each maximizer $x_H$ of $H(\nabla u)$ on $\overline\Omega$ satisfies, for some $i\in\{1,2\}$,
\[
x_H\in\partial D_i^\eps,\qquad a_i=\max_{j=1,2}a_j,\qquad (Tx_H)'=O(\eps^{1+\gamma}).
\]
Each maximizer $x_E$ of $|\nabla u|$ on $\overline\Omega$ satisfies, for some $i\in\{1,2\}$,
\[
x_E\in\partial D_i^\eps,\qquad m_i=\max_{j=1,2}m_j,\qquad (Tx_E)'=\eps w_i+O(\eps^{1+\gamma}).
\]
\end{theorem}

The normalization in \eqref{peakexp} uses the actual potential difference. A relative error of order $\eps$ in $C_1-C_2$ can already change the constant term in the normalized peak. For two equal disks of radius $r$ with $H=|\cdot|$ and $p=2$, both corrections equal $1/(6r)$. In the original coordinates, let $P_i^\eps=(-1)^{i+1}\eps\nabla H(e_n)/2$. For $x_H$ on face $i$ and $x_E$ on face $j$,
\begin{equation}\label{physicalpeaks}
x_H=P_i^\eps+O(\eps^{1+\gamma}),\qquad x_E=P_j^\eps+\eps(w_j,0)+O(\eps^{1+\gamma}).
\end{equation}
Indeed, $h_i(y')=O(\eps^2)$ for $|y'|=O(\eps)$ and $T^{-1}y=(y'+by_n,y_n)$. If $i\ne j$, their normal separation is $c_H\eps+O(\eps^2)$. On the same face their distance is $\eps|w_i|+O(\eps^{1+\gamma})$, of order $\eps$ if $\mathsf G_i b\ne0$. Remark~\ref{wulffpeak} illustrates this for unequal Wulff inclusions.

The two norms can also select different inclusions. Put $\Delta\mathsf G=\mathsf G_1-\mathsf G_2$, $\Delta\mathcal H=\mathcal H_1-\mathcal H_2$ and $Q_b=b^{\mathsf T}\Delta\mathsf G b$. Since $\mathsf G_2=\mathsf G-\mathsf G_1$, we have $\mathsf G_1\mathsf G^{-1}\mathsf G_1-\mathsf G_2\mathsf G^{-1}\mathsf G_2=\Delta\mathsf G$. Hence
\begin{equation}\label{peakfaces}
a_1-a_2=\frac{\Delta\mathcal H}{2(p-1)},\qquad m_1-m_2=\frac{\Delta\mathcal H}{2c_H(p-1)}+\frac{Q_b}{2}.
\end{equation}
Under the blow-up hypothesis of Theorem~\ref{peak}, the Finsler maximum lies on the face of larger anisotropic mean curvature if the curvatures differ. For $b\ne0$, the Euclidean comparison also involves the difference $Q_b/|b|^2$ of the normal curvatures in the direction $b/|b|$. The two differences in \eqref{peakfaces} cannot have strictly opposite signs when $\Delta\mathsf G$ is semidefinite, in particular when $n=2$.

If $\Delta\mathcal H\,Q_b<0$, the coefficient $m_1-m_2$ changes sign exactly once for $p>1$. In fact,
\begin{equation}\label{switchindex}
p_*=1-\frac{\Delta\mathcal H}{c_H Q_b},\qquad m_1-m_2=\frac{Q_b(p-p_*)}{2(p-1)}.
\end{equation}
At $p=p_*$ the first Euclidean corrections agree. The expansion \eqref{peakexp} alone does not imply that both faces attain the maximum at this exponent for a positive gap.

\begin{corollary}\label{peakexample}
Under the hypotheses of Theorem~\ref{main}, the boundary datum $\varphi(x)=x_n$ gives $\mathsf F_0>0$ for $p\ge p_c$ and $U_1>U_2$ for $1<p<p_c$. In particular, $|C_1-C_2|/\eps\to\infty$.

Keep this voltage and the geometry fixed. Suppose that for some ordering $(i,j)$ of $(1,2)$,
\[
\mathcal H_i>\mathcal H_j,\qquad b^{\mathsf T}\mathsf G_i b<b^{\mathsf T}\mathsf G_j b .
\]
Let $p_*$ be given by \eqref{switchindex}. For each fixed $p>1$ and all sufficiently small $\eps$, every maximizer of $H(\nabla u)$ lies on $\partial D_i^\eps$. Every maximizer of $|\nabla u|$ lies on $\partial D_i^\eps$ if $1<p<p_*$ and on $\partial D_j^\eps$ if $p>p_*$. Let $\mathcal I\subset(1,\infty)$ be any compact interval with $p_*$ in its interior. For every sufficiently small $\eps>0$, both inclusions attain the global Euclidean maximum at some $p_\eps\in\mathcal I$. Every such exponent satisfies
\[
|p_\eps-p_*|\le C_{\mathcal I}\eps^\gamma .
\]

For $n\ge3$ and $b\ne0$, any prescribed $p_*>1$ can be realized with $i=1$ by a fixed pair of ellipsoids in an ellipsoidal domain.
\end{corollary}

\begin{figure}[htbp]
\centering
\figurestyle
\scalebox{0.7875}{%
\begin{tikzpicture}[x=1cm,y=1cm,line cap=round,line join=round,
    every node/.style={inner sep=1pt},font=\normalsize]
  \definecolor{edge}{RGB}{33,49,63}
  \definecolor{metal}{RGB}{217,231,240}
  \definecolor{guide}{RGB}{111,130,143}
  \definecolor{finsler}{RGB}{0,91,137}
  \definecolor{euclid}{RGB}{174,67,18}
  \tikzset{projection/.style={draw=guide,line width=.43pt,dash pattern=on 1.7pt off 1.55pt},
    dimension/.style={draw=edge,line width=.47pt,
      {Stealth[length=3.4pt,width=3pt]}-{Stealth[length=3.4pt,width=3pt]}},
    curve/.style={draw=edge,line width=.72pt}}
  % A disk and a diamond distinguish the two fields also in monochrome.
  \def\Hmark#1{\filldraw[fill=finsler,draw=white,line width=.6pt] #1 circle[radius=3.1pt];}
  \def\Emark#1{\begin{scope}[shift={#1}]
    \filldraw[fill=euclid,draw=white,line width=.6pt]
      (0,3.95pt)--(3.95pt,0)--(0,-3.95pt)--(-3.95pt,0)--cycle;
  \end{scope}}
  % The three sections use the same geometry in y=Tx.
  % For eta=1/4 the displacement magnitudes in (a) and (c) have ratio 3:4.
  \def\neck{%
    \fill[metal] (-2.13,1.52)--(-2.13,.831)
      .. controls (-.71,.423) and (.71,.423) .. (2.13,.831)--(2.13,1.52)--cycle;
    \fill[metal] (-2.13,-1.52)--(-2.13,-.933)
      .. controls (-.71,-.389) and (.71,-.389) .. (2.13,-.933)--(2.13,-1.52)--cycle;
    \draw[curve] (-2.13,.831) .. controls (-.71,.423) and (.71,.423) .. (2.13,.831);
    \draw[curve] (-2.13,-.933) .. controls (-.71,-.389) and (.71,-.389) .. (2.13,-.933);
    \node[text=edge] at (-1.48,1.12) {$\widetilde D_1^\eps$};
    \node[text=edge] at (1.48,-1.14) {$\widetilde D_2^\eps$};}
  \def\Hpeak{%
    \draw[projection] (0,-.523)--(0,.523);
    \Hmark{(0,.525)}
    \node[text=finsler] at (0,.944) {$Tx_H$};}
  \begin{scope}[xshift=2.00cm]
    \neck \Hpeak
    \node[font=\small] at (0,1.92) {(a)\enspace Same face, $1<p<p_*$};
    \draw[projection] (1.08,-.055)--(1.08,.604);
    \draw[dimension] (0,.025)--(1.08,.025);
    \node at (.54,-.242) {$\eps|w_1|$};
    \Emark{(1.08,.604)}
    \node[text=euclid] at (1.08,1.027) {$Tx_E$};
  \end{scope}
  \begin{scope}[xshift=6.90cm]
    \neck
    \node[font=\small] at (0,1.92) {(b)\enspace Euclidean tie, $p=p_\eps$};
    % At the gap-dependent exponent the diamonds indicate the two
    % maximizing faces only. No uniform location estimate is used.
    \Emark{(1.08,.604)}
    \Emark{(-1.44,-.7115)}
    \node[text=euclid,font=\small] at (0,-.018)
      {$\max\limits_{\partial D_1^\eps}|\nabla u|=\max\limits_{\partial D_2^\eps}|\nabla u|$};
  \end{scope}
  \begin{scope}[xshift=11.80cm]
    \neck \Hpeak
    \node[font=\small] at (0,1.92) {(c)\enspace Opposite faces, $p>p_*$};
    \draw[projection] (-1.44,-.7115)--(-1.44,.065);
    \draw[dimension] (-1.44,-.025)--(0,-.025);
    \node at (-.72,.24) {$\eps|w_2|$};
    \Emark{(-1.44,-.7115)}
    \node[text=euclid] at (-1.44,-1.132) {$Tx_E$};
  \end{scope}
  % Plot the signed differences of the first corrections, scaled by
  % positive factors. The crossing is at p_*, not an assertion about p_eps.
  \begin{scope}[yshift=-3.53cm]
    \draw[edge,line width=.48pt,-{Stealth[length=4.4pt]}] (0,-.06)--(0,1.46);
    \draw[edge,line width=.48pt,-{Stealth[length=4.4pt]}] (-.065,0)--(14.12,0) node[right] {$p$};
    \node[anchor=east] at (-.12,0) {$0$};
    \node[anchor=north] at (0,-.125) {$1$};
    \draw[projection] (6.9,1.10)--(6.9,0);
    \draw[finsler,line width=1.05pt] (0,1.10)--(13.8,1.10);
    \draw[euclid,line width=1.05pt] (0,1.10)--(13.8,-1.10);
    \node[text=finsler] at (6.9,1.462) {$(p-1)(a_1-a_2)/c_H$};
    \node[text=euclid] at (9.58,-1.078) {$(p-1)(m_1-m_2)$};
    \foreach \u/\v in {2.00/.781159,11.80/-.781159}{
       \Hmark{(\u,1.10)} \Emark{(\u,\v)}
    }
    \filldraw[fill=white,draw=edge,line width=.65pt] (0,1.1) circle[radius=1.9pt];
    \draw[edge,line width=.52pt] (6.9,.068)--(6.9,-.068);
    \node[anchor=north] at (6.9,-.13) {$p_*$};
    \node[anchor=north] at (6.9,-.55) {$(m_1=m_2)$};
  \end{scope}
\end{tikzpicture}%
}
\caption{Peak separation and transfer for the ellipsoids in Corollary~\ref{peakexample} with $\varphi=x_n$. For fixed $p$, (a) and (c) show the leading positions of the Finsler (disk) and Euclidean (diamond) peaks in sections of $\widetilde D_i^\eps=TD_i^\eps$ along $b$. The diamonds in (b) indicate that both faces attain the global Euclidean maximum at $p_\eps=p_*+O(\eps^\gamma)$. The graph shows the scaled differences in \eqref{peakfaces}, with $m_1=m_2$ at $p_*$.}
\label{fig:peaktransfer}
\end{figure}
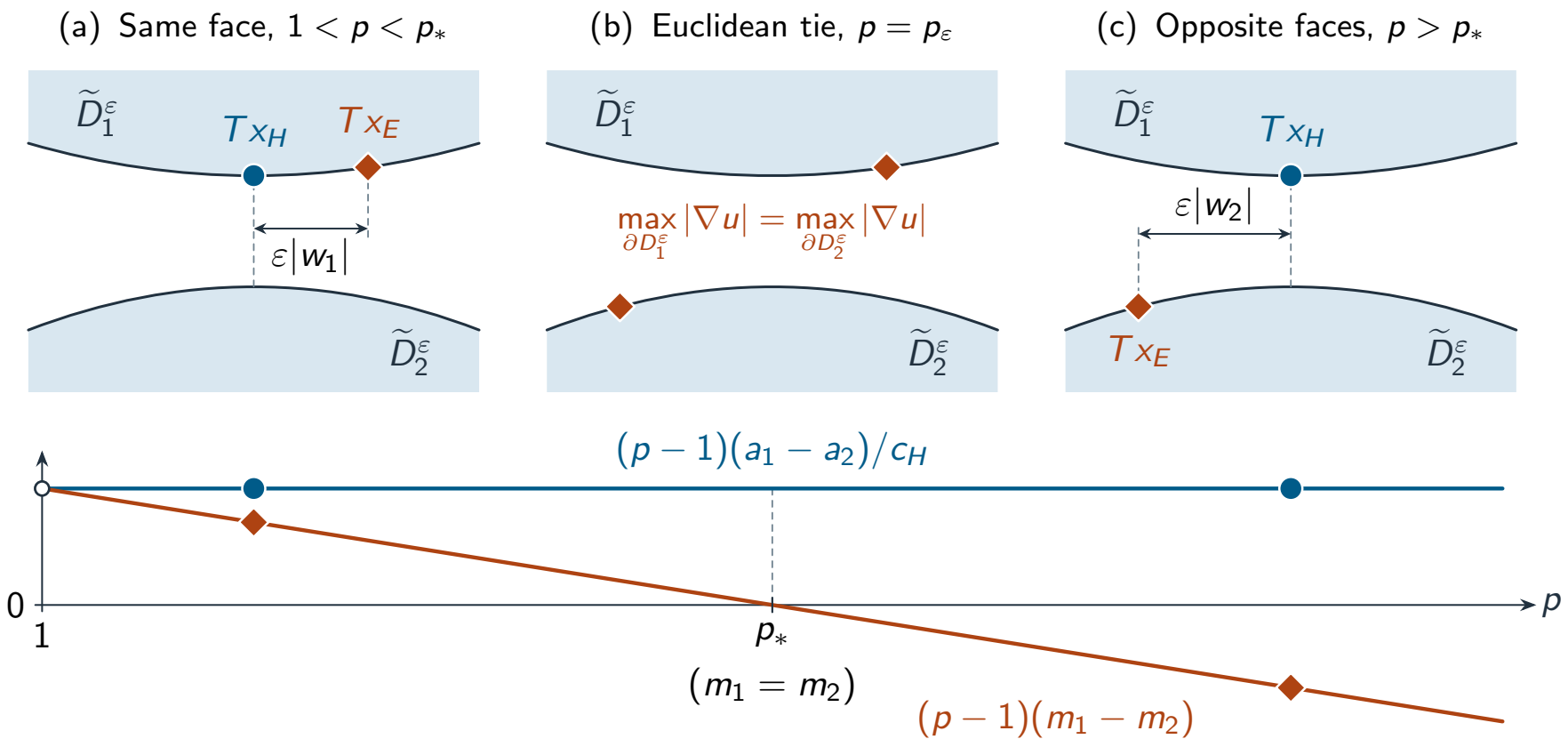

To express the gradient expansion of Theorem~\ref{main} in the original coordinates, we correct the vertical interpolant using the same vector $b$ that appears in $w_i$. Set $a=\nabla H(e_n)$ and define
\begin{equation}\label{pprof}
\bar v(x) =\frac{x_n+\frac{c_H\eps}{2} +h_2^0\!\left(x'+\frac{\eps a'}2\right)} {\bar\delta(x')},\quad\mbox{where}~\bar\delta(x') =c_H\eps +h_1^0\!\left(x'-\frac{\eps a'}2\right) +h_2^0\!\left(x'+\frac{\eps a'}2\right).
\end{equation}
For a sufficiently small fixed $R>0$, the neck in these coordinates is
\[
\bar\Omega_R:=\left\{x:|x'|<R,\ -\frac{c_H\eps}{2} -h_2^0\!\left(x'+\frac{\eps a'}2\right) <x_n< \frac{c_H\eps}{2} +h_1^0\!\left(x'-\frac{\eps a'}2\right)\right\}.
\]
The corrected profile is
\[
\psi(x)=\bar v(x) -\bigl(b\cdot\nabla_{x'}\bar\delta(x')\bigr) \bar v(x)\bigl(1-\bar v(x)\bigr).
\]
Here and below, $\nabla_{x'}\bar\delta(x')$ denotes the tangential derivative.

\begin{theorem}\label{pexp}
Under the hypotheses of Theorem~\ref{main}, there exists a sufficiently small fixed constant $\theta'>0$ such that
\begin{equation}\label{pper}
|v(x)-\psi(x)|\le C\bar\delta(x'),\qquad |\nabla(v-\psi)(x)|\le C \quad\text{in }\bar\Omega_R.
\end{equation}
The components of the gradient satisfy
\begin{equation}\label{pcomp}
\begin{aligned}
\nabla_{x'}u(x)
&=\frac{C_1-C_2}{\bar\delta(x')}
\Big(
\nabla_{x'} h_2^0\Big(x'+\frac{\eps a'}2\Big)
-\bar v(x)\nabla_{x'}\bar\delta(x')
\Big)+O(1),
\\
\partial_{x_n}u(x)
&=\frac{C_1-C_2}{\bar\delta(x')}
\big(1-\bigl(b\cdot\nabla_{x'}\bar\delta(x')\bigr)
\bigl(1-2\bar v(x)\bigr)\big)+O(1).
\end{aligned}
\end{equation}
The remainders in \eqref{pcomp} are uniform in $\bar\Omega_R$ and can be replaced by $O(|C_1-C_2|)$ in the region $\bar\delta(x')\le\theta'|C_1-C_2|$.
\end{theorem}
Remark~\ref{pcorr} shows that for $b\ne0$ and $\varphi(x)=x_n$, the gradient error of the vertical interpolant $C_2+(C_1-C_2)\bar v$ diverges precisely when $1<p<n$.

For Wulff inclusions, both contact Hessians are multiples of the tangential curvature matrix of $\partial\mathcal W_H$ at $a$, given by
\[
\mathsf{G}_{\mathcal W} :=c_HD^2(H^\circ)(a)|_{e_n^\perp}.
\]
For $r_1,r_2>0$, consider the touching Wulff inclusions
\(
D_1^0=r_1(\operatorname{int}\,\mathcal W_H+a),\,
D_2^0=r_2(\operatorname{int}\,\mathcal W_H-a),
\)
assumed to be compactly contained in $D$. They satisfy the contact conditions in \eqref{h1h14}, with relative curvature matrix
\begin{equation}\label{wulff-G}
\mathsf{G}=\rho \mathsf{G}_{\mathcal W},\qquad \rho:=\frac1{r_1}+\frac1{r_2},\qquad \det\mathsf{G}=\rho^{\,n-1}\det\mathsf{G}_{\mathcal W}.
\end{equation}
Thus Theorem~\ref{main} and Corollary~\ref{maxg} apply to these inclusions.

\begin{corollary}\label{wulff}
For these Wulff inclusions and $p\ge p_c$, the amplitude in \eqref{dasy} is
\[
\mathsf{A}_{\mathsf{F}_{0}}=\operatorname{sgn}(\mathsf{F}_{0}) \Big(\frac{\rho^{(n-1)/2}K_{p,n}\sqrt{\det\mathsf{G}_{\mathcal W}}} {H(e_n)^{(n+1)/2}}|\mathsf{F}_{0}|\Big)^{1/(p-1)}.
\]
\end{corollary}

\subsection{Related work and outline of the proof}

For Wulff inclusions~\cite{ga1,ga}, $H$ fixes each contact Hessian up to scale. At $p=2$, the leading coefficient of the maximal field depends on the touching flux $\mathsf F_0$ for $n=2,3$ and on $U_1-U_2$ for $n\ge4$. For general inclusions the quadratic gap determines only $\mathsf G_1+\mathsf G_2$, whereas peak selection involves the two Hessians separately.

In the isotropic case, Dong, Yang, and Zhu \cite[Theorem~1.1]{DYZ} identified the leading normal field. Li, Zhang, and Zhou \cite[Theorem~1.1 and Remark~1.2]{LZZ} also determined the singular tangential components and obtained the leading asymptotics of the maximal gradient. For the profile \eqref{prof} and general $H$, the curvature correction also determines the error at the two translated contact points. Suppose $|C_1-C_2|/\eps\to\infty$. Since $\nabla v(P_i^\eps)=e_n/(c_H\eps)$, Lemma~\ref{peaklocal} and $Z'(2-i)=a_i$ in \eqref{peakpoly} give the matrix-side traces
\[
\frac{\nabla E(P_i^\eps)}{C_1-C_2}=\frac{a_i}{c_H}e_n+O(\eps^\gamma)\quad(i=1,2),\qquad a_1+a_2=\frac{\mathcal H_1+\mathcal H_2}{6(p-1)}>0.
\]
Thus at least one normalized trace has a nonzero limit. Remark~\ref{localnorm} shows that both curvature comparisons in \eqref{peakfaces} depend on $H$ only through its value and first two derivatives at $e_n$.

For $\varphi=x_n$, Dong, Yang, and Zhu~\cite[Proposition~1.4]{DYZ} proved positivity for two equal balls in a symmetric domain. A truncation of the difference between the touching solution and a translate of $x_n$ gives the strict flux bound \eqref{peakflux} without symmetry assumptions. Compactness then yields uniform blow-up for $p$ in compact subintervals of $(1,\infty)$, even across $p_c$.

The choice of interpolation direction is dictated by the mixed derivatives in the equation. For the vertical interpolant $\bar v$ in the original coordinates we find
\[
\Div\mathcal A_H(\nabla\bar v) =-2\bar\delta(x')^{-p}\sum_{i<n}D\mathcal A_H(e_n)_{in}\partial_{x_i}\bar\delta(x') +O(\bar\delta(x')^{1-p}).
\]
Since $D\mathcal A_H(e_n)_{in}=(p-1)c_H^p b_i$ for $i<n$, the mixed term vanishes in the isotropic case but can have order $\bar\delta(x')^{1/2-p}$ for oblique flux. The resulting error in the normal component of the field can itself be singular, as shown in Remark~\ref{pcorr}. The shear \eqref{shear} preserves each contact Hessian and transforms $H$ into $\widetilde H(\xi)=H(T^{\mathsf T}\xi)$, for which
\[
\nabla_{\xi'}\widetilde H(e_n)=0,\qquad D\widetilde{\mathcal A}_H(e_n)_{in}=0\quad(i<n).
\]
Consequently $|\Div\widetilde{\mathcal A}_H(\nabla\widehat v)|\le C\delta(y')^{1-p}$. The correction to $\bar v$ following \eqref{pprof} expresses this cancellation in the original coordinates.

In the adapted coordinates, the barriers of \cite{LZZ} bound $|E|$ by a constant times the local thickness. Where the thickness is small compared with $|C_1-C_2|$, interpolation with a rescaled $C^{1,\alpha}$ bound keeps the gradient segments in the linearization away from zero. The mixed coefficient cancellation controls the source. The vertical Poincar\'e inequality for $E$, which vanishes on both faces, then gives the factor of the thickness needed in the energy iteration.

To determine the potential difference, we approximate competitors at contact by admissible potentials for positive gaps. Strong $W^{1,p}$ convergence then gives the limiting difference for $p<p_c$. For $p\ge p_c$ the potentials coalesce, and the singular term in the flux balance \eqref{ineq} is
\[
\sgn(C_1-C_2)|C_1-C_2|^{p-1}\int_{|y'|<\rho}\widetilde H(-\nabla h_1(y'),1)^p \big(c_H\eps+h_1(y')+h_2(y')\big)^{1-p}\,\dd y'.
\]
For fixed cap radius $\rho$, uniform integrability gives convergence of the integrated remainder to the negative of the flux through the touching cap. Subtracting this limit from \eqref{outerlim} recovers the full signed flux $\mathsf F_0$ in \eqref{fluxlimit}. Evaluating the integral gives \eqref{dasy}.

The inner gradient bound localizes the peaks to $|(Tx)'|=O(\eps)$ within a neck of tangential scale $\sqrt\eps$. On the finer scale, the two contact Hessians prescribe separate quadratic data for the first correction. Lemma~\ref{peaklocal} yields $C^1$ expansions of both field strengths up to the faces, excluding interior maxima and locating the peaks. The linear term introduced by the shear gives the Euclidean shift $\eps w_i$ and the extra term in $m_i$.

Section~\ref{sec2} develops the estimates in adapted coordinates. In Section~\ref{sec3} we prove convergence to the touching solution and use boundary gradient estimates to determine the potential difference. In Section~\ref{sec4} we bound the gradient of the remainder by energy iteration and derive the expansion in the original coordinates. Section~\ref{sec5} gives the first curvature correction to the peaks and proves that the Euclidean peak can change faces as $p$ varies.

\section{Anisotropic structure and adapted coordinates}\label{sec2}

The change of variables \eqref{shear} leaves both contact Hessians unchanged and makes the normal flux vertical. This removes the leading mixed derivatives from the equation for the comparison profile.

\subsection{Dual norms and adapted coordinates}

Euler's identity and duality give, for $\xi\ne0$,
\[
\nabla H(\xi)\cdot\xi=H(\xi),\qquad D^2H(\xi)\xi=0,\qquad H^\circ(\nabla H(\xi))=1,\qquad \nabla H^\circ(\nabla H(\xi))=\frac{\xi}{H(\xi)} .
\]
Indeed, strict convexity of the unit ball gives a unique maximizer $\xi/H(\xi)$ in the definition of $H^\circ(\nabla H(\xi))$. The gradients of $H^2/2$ and $(H^\circ)^2/2$ are inverse maps, by strict convexity and duality. Thus \eqref{Hass} and the inverse function theorem give $H^\circ\in C^3(\R^n\setminus\{0\})$ with positive definite $D^2((H^\circ)^2/2)$ there. See also \cite{ga1,ga,bcs}.

\begin{lemma}\label{shgeo}
The family \eqref{fam} satisfies
\begin{equation}\label{edist}
\dist_{H^\circ}(D_1^\eps,D_2^\eps)=\eps.
\end{equation}
Under the change of variables $y=Tx$ in \eqref{shear}, set
\[
\widetilde D=TD,\qquad \widetilde D_i^\eps=TD_i^\eps,\qquad \widetilde u(y)=u(T^{-1}y),\qquad \widetilde H(\xi)=H(T^{\mathsf T}\xi).
\]
Then $\widetilde H$ satisfies \eqref{Hass}, with possibly different ellipticity constants, and
\begin{equation}\label{adid}
\widetilde H(e_n)=c_H,\qquad \nabla\widetilde H(e_n)=c_He_n,\qquad \nabla\widetilde{\mathcal A}_H(e_n)_{in}=0\quad(i<n),
\end{equation}
where $\widetilde{\mathcal A}_H=\nabla(\widetilde H^p/p)$. Moreover,
\begin{equation}\label{afam}
\widetilde D_i^\eps =\widetilde D_i^0+(-1)^{i+1}\frac{c_H\eps}{2}e_n.
\end{equation}
The energy, each inclusion flux, and both contact Hessians $\mathsf G_i$ are preserved.
\end{lemma}

\begin{proof}
For $x\in\overline{D_1^\eps}$ and $z\in\overline{D_2^\eps}$, the common supporting plane of the touching inclusions gives $x_n-z_n\ge c_H\eps$. Hence
\[
H^\circ(x-z) \ge\frac{(x-z)\cdot e_n}{H(e_n)} \ge\eps.
\]
Equality holds at the translated contact points $x=\eps\nabla H(e_n)/2$ and $z=-\eps\nabla H(e_n)/2$. Approximation from the interiors proves \eqref{edist}. Since $T\nabla H(e_n)=c_He_n$ and $T^{\mathsf T}e_n=e_n$, \eqref{fam} gives \eqref{afam}. Furthermore,
\[
\nabla\widetilde H(e_n)=T\nabla H(e_n)=c_He_n, \qquad D^2\bigl(\tfrac{\widetilde H^2}{2}\bigr)(\xi) =T D^2\bigl(\tfrac{H^2}{2}\bigr)(T^{\mathsf T}\xi)T^{\mathsf T}.
\]
Together with homogeneity, these identities yield
\[
D\widetilde{\mathcal A}_H(e_n)e_n=(p-1)c_H^pe_n
\]
and hence \eqref{adid}.

For the variational quantities, we use
\[
\nabla_xu=T^{\mathsf T}\nabla_y\widetilde u,\qquad \widetilde{\mathcal A}_H(\xi)=T\mathcal A_H(T^{\mathsf T}\xi),\qquad \det T=1.
\]
The change of variables preserves the energy. Since $\nu_y\,dS_y=T^{-\mathsf T}\nu_x\,dS_x$, the transformed equation and the flux identity are
\[
\Div_y\widetilde{\mathcal A}_H(\nabla_y\widetilde u)=0,\qquad \widetilde{\mathcal A}_H(\nabla_y\widetilde u)\cdot\nu_y\,dS_y =\mathcal A_H(\nabla_xu)\cdot\nu_x\,dS_x.
\]
Finally, let $x_n=f(x')$ describe either facing boundary at contact. The implicit function theorem gives a local $C^{2,\gamma}$ graph $y_n=\widetilde f(y')$ satisfying
\[
\widetilde f(y')=f(y'+b\widetilde f(y')),\quad \widetilde f(0)=0,\quad \nabla\widetilde f(0)=0,\quad D^2\widetilde f(0)=D^2f(0).
\]
Applying these identities to both boundaries shows that $\mathsf{G}$ is preserved.
\end{proof}

To describe the neck compactly, set
\[
g_1(y')=\frac{c_H\eps}{2}+h_1(y'), \qquad g_2(y')=-\frac{c_H\eps}{2}-h_2(y'),
\]
so that $\delta(y')=g_1(y')-g_2(y')$ and the two facing boundaries are $y_n=g_1(y')$ and $y_n=g_2(y')$, respectively. The gradient of the profile \eqref{prof} in the original coordinates is
\begin{equation*}
\nabla v(x)=\frac{T^{\mathsf T}}{\delta(y')} \begin{pmatrix} \nabla h_2(y')-\widehat v(y)\nabla(h_1+h_2)(y')\\ 1 \end{pmatrix}, \qquad y=Tx.
\end{equation*}
When $H(\xi)=|\xi|$, we have $b=0$ and $T=I$, and \eqref{prof} reduces to the usual vertical interpolation.

Until the original coordinates are explicitly restored, we work in the adapted coordinates. For simplicity, we write $x,D,D_i^\eps,H,u,\varphi,v$ for $y,\widetilde D,\widetilde D_i^\eps,\widetilde H,\widetilde u,\varphi\circ T^{-1},\widehat v$, respectively. The quantities $c_H$ and $\mathsf{G}$ retain their original values, and the definitions of $g_1(y'),g_2(y'),\delta(y')$ above remain valid with $y$ replaced by $x$. For $0<r\le2R$, the neck and its top and bottom boundaries in these coordinates are
\[
\Omega_r=\{x:|x'|<r,\ g_2(x')<x_n<g_1(x')\},\qquad \Gamma_r^\pm=\{x:|x'|<r,\ x_n=g_{1,2}(x')\},
\]
respectively. We use $\Omega_r^\eps$ and $\Gamma_r^{\pm,\eps}$ when recording the gap parameter. At contact we set $\Omega^0=D\setminus\overline{D_1^0\cup D_2^0}$, $\delta_{\rm touch}(x')=h_1(x')+h_2(x')$ and exclude the origin from facewise derivative estimates. We write $D'$ for tangential differentiation and use subscripts for partial derivatives. In particular, $\delta_i(x')=\partial_i\delta(x')$ and $\delta_{ij}(x')=\partial_{ij}\delta(x')$ for $i,j<n$.

By \eqref{h12} and Taylor's formula,
\begin{equation}\label{gapex}
\delta(x') =c_H\eps+\frac12x'^{\mathsf T}\mathsf{G}x'+O(|x'|^{2+\gamma}), \qquad C^{-1}(\eps+|x'|^2)\le\delta(x')\le C(\eps+|x'|^2).
\end{equation}
Consequently,
\begin{equation}\label{igpi}
|\nabla_{x^{\prime}}g_i(x')| +|\nabla_{x^{\prime}}\delta(x')| \le C\sqrt{\delta(x')},\quad |\nabla_{x^{\prime}}\sqrt{\delta(x')}|\le C,\quad |\nabla_{x^{\prime}}^2g_i(x')| +|\nabla_{x^{\prime}}^2\delta(x')|\le C.
\end{equation}
It follows that, for some fixed $\ell>0$,
\begin{equation*}
\frac12\delta(x_0')\le\delta(x')\le2\delta(x_0') \qquad\text{if }|x'-x_0'|\le\ell\sqrt{\delta(x_0')}.
\end{equation*}

\subsection{Structure and local estimates}

We first establish the growth, ellipticity, homogeneity, and monotonicity properties of the flux $\mathcal A_H$.

\begin{lemma}\label{struc}
For $\xi\ne0$ and $\zeta\in\R^n$, the flux $\mathcal A_H(\xi)=H(\xi)^{p-1}\nabla H(\xi)$ satisfies
\begin{equation}\label{strbd}
c|\xi|^p\le H(\xi)^p\le C|\xi|^p,\quad |\mathcal A_H(\xi)|\le C|\xi|^{p-1},\quad c|\xi|^{p-2}|\zeta|^2 \le \nabla \mathcal A_H(\xi)[\zeta,\zeta] \le C|\xi|^{p-2}|\zeta|^2.
\end{equation}
The first two estimates hold also at $\xi=0$ since $\mathcal A_H(0)=0$.
For $t\ne0$ and $\xi\ne0$,
\begin{equation}\label{homog}
\mathcal A_H(t\xi)=|t|^{p-2}t\mathcal A_H(\xi),\qquad \nabla \mathcal A_H(t\xi)=|t|^{p-2}\nabla\mathcal A_H(\xi),\qquad \mathcal A_H(\xi)\cdot\xi=H(\xi)^p.
\end{equation}
Moreover, $\mathcal A_H$ is strictly monotone.
\end{lemma}

\begin{proof}
Define
\[
Q(\xi):=D^2\bigl(\tfrac{H^2}{2}\bigr)(\xi) =H(\xi)D^2H(\xi)+\nabla H(\xi)\otimes\nabla H(\xi).
\]
Convexity of $H$ and direct differentiation of the flux give, respectively,
\[
0\le\nabla H(\xi)\otimes\nabla H(\xi)\le Q(\xi),\qquad \nabla\mathcal A_H(\xi) =H(\xi)^{p-2} \big(Q(\xi)+(p-2)\nabla H(\xi)\otimes\nabla H(\xi)\big).
\]
Euler's identity yields $Q(\xi)[\xi,\xi]=H(\xi)^2$, while \eqref{Hass} gives
\[
\lambda|\xi|^2\le H(\xi)^2\le\Lambda|\xi|^2.
\]
The matrix in parentheses lies between $\min\{1,p-1\}Q(\xi)$ and $\max\{1,p-1\}Q(\xi)$, which proves \eqref{strbd}. The identities in \eqref{homog} follow from homogeneity. Finally, the strict convexity of $H^p$ gives
\begin{equation}\label{mono}
(\mathcal A_H(\xi)-\mathcal A_H(\eta))\cdot(\xi-\eta)>0 \qquad\text{for }\xi\ne\eta,
\end{equation}
which is the asserted strict monotonicity.
\end{proof}

We use the following consequence of \eqref{mono} throughout. On a bounded Lipschitz domain, a weak subsolution lies below a weak supersolution whenever their traces are ordered. Indeed, testing with the positive part of their difference gives zero gradient for that positive part.

\begin{lemma}\label{reg}
Let
\[
Q_r=\{x:|x'|<r,\ \beta_2(x')<x_n<\beta_1(x')\}, \qquad \tfrac{1}{2}\le\beta_1-\beta_2\le2\quad\text{in }B'_2,
\]
with uniformly bounded $C^{2,\gamma}$ norms for $\beta_i$. The following estimates are uniform for these graph bounds.

\textup{(i)} If $w\in W^{1,p}(Q_2)\cap L^\infty(Q_2)$ solves $\Div\mathcal A_H(\nabla w)=0$ in $Q_2$ and has constant values on the two graph faces, then, for some $\alpha\in(0,\gamma)$ and every fixed $0<r<2$,
\begin{equation}\label{hold}
\|\nabla w\|_{C^{0,\alpha}(\overline{Q_r})}\le C_r\|w\|_{L^\infty(Q_2)} .
\end{equation}

\textup{(ii)} Suppose $z\in W^{1,2}(Q_2)$ has zero trace on the two graph faces and solves $\Div(M\nabla z)=f$ in $Q_2$, where $M$ is uniformly elliptic with bounded $C^{0,\alpha}$ norm and $f\in C^{0,\alpha}(\overline{Q_2})$. With $C$ depending only on $n$, $\alpha$, the graph bounds, the ellipticity constants and the $C^{0,\alpha}$ bound for $M$, we have
\begin{equation}\label{lin}
\|\nabla z\|_{L^\infty(Q_1)} \le C\big(\|z\|_{L^2(Q_{\frac{3}{2}})} +\|f\|_{C^{0,\alpha}(\overline{Q_{\frac{3}{2}}})}\big).
\end{equation}
\end{lemma}

\begin{proof}
Use interior balls and boundary patches meeting just one face. Their radii can be chosen uniformly on any fixed smaller cylinder because the slopes are bounded and the vertical separation is at least $1/2$. For \textup{(i)}, \eqref{strbd} gives the structural bounds of \cite{Toik84,Lie88} with growth function $g(t)=t^{p-1}$ and $tg'(t)/g(t)=p-1$. After normalization by the supremum norm, the boundary data on each patch are constants of modulus at most one. The interior and Dirichlet boundary estimates therefore give \eqref{hold}.

For \textup{(ii)}, apply the local boundedness estimates \cite[Theorems~8.17 and~8.25]{c-23} to $z$ and $-z$ on interior balls and on balls meeting a graph face. In the boundary estimate the positive part of each trace is zero. The balls can be chosen with doubled radii still away from the lateral boundary of $Q_{3/2}$. These bounds and the local $C^{1,\alpha}$ estimate on the smaller patches, including those with zero Dirichlet trace \cite[Corollary~8.36]{c-23}, give, respectively,
\[
\|z\|_{L^\infty(Q_{\frac{5}{4}})}\le C\big(\|z\|_{L^2(Q_{\frac{3}{2}})}+\|f\|_{L^\infty(Q_{\frac{3}{2}})}\big),\quad \|\nabla z\|_{L^\infty(Q_1)} \le C\big(\|z\|_{L^\infty(Q_{\frac{5}{4}})} +\|f\|_{C^{0,\alpha}(\overline{Q_{\frac{5}{4}}})}\big).
\]
Combining the two estimates proves \eqref{lin}.
\end{proof}

\subsection{Mixed coefficients and the interpolation profile}

For $\xi\ne0$ set
\[
P_H(\xi)=H(\xi)^{2-p}D\mathcal A_H(\xi) =D^2\bigl(\tfrac{H^2}{2}\bigr)(\xi)+(p-2)\nabla H(\xi)\otimes\nabla H(\xi).
\]
By Lemma~\ref{struc}, $\lambda_* I\le P_H\le\Lambda_* I$ for fixed positive constants. This matrix is even, homogeneous of degree zero and $C^1$ on the unit sphere. Since $(P_H)_{in}(\pm e_n)=0$ for $i<n$ by \eqref{adid}, comparison of $\xi/|\xi|$ with $\sgn(\xi_n)e_n$ gives
\begin{equation}\label{estih}
|(P_H)_{in}(\xi)|\le C\frac{|\xi'|}{|\xi_n|} \qquad (i<n,\ \xi_n\ne0).
\end{equation}

\begin{lemma}
In the adapted coordinates the profile $v$ satisfies, for $i,j<n$,
\begin{equation}\label{vder}
v_n=\delta(x')^{-1},\quad v_{nn}=0,\quad |v_i|\le C\delta(x')^{-1/2},\quad |v_{in}|\le C\delta(x')^{-3/2},\quad |v_{ij}|\le C\delta(x')^{-1}.
\end{equation}
In particular,
\begin{equation}\label{vv-pl}
|\delta(x')\nabla v-e_n|\le C\sqrt{\delta(x')},\qquad |\Div\mathcal A_H(\nabla v)|\le C\delta(x')^{1-p}\quad\text{in }\Omega_{2R}.
\end{equation}
\end{lemma}

\begin{proof}
Differentiating $\delta(x') v(x)=x_n-g_2(x')$ gives
\[
\delta(x') v_i=-(g_2)_i-v\delta_i(x'),\quad \delta(x') v_{in}=-\frac{\delta_i(x')}{\delta(x')},\quad \delta(x') v_{ij}=-(g_2)_{ij}-v\delta_{ij}(x')-v_i\delta_j(x')-v_j\delta_i(x') .
\]
Now \eqref{igpi} gives \eqref{vder}. The mixed coefficients of $P_H(\nabla v)$ are $O(\sqrt{\delta(x')})$ by \eqref{estih}, so
\[
|\Div\mathcal A_H(\nabla v)| \le C\delta(x')^{2-p}\bigl(\delta(x')^{-1}+\sqrt{\delta(x')}\,\delta(x')^{-3/2}\bigr) \le C\delta(x')^{1-p} . \qedhere
\]
\end{proof}

For this paragraph only, we return to the original coordinates and norm. The same calculation for $\bar v$, using
$D\mathcal A_H(\bar\delta(x')\nabla\bar v)=D\mathcal A_H(e_n)+O(\sqrt{\bar\delta(x')})$, gives
\[
\Div\mathcal A_H(\nabla\bar v) =-2\bar\delta(x')^{-p}\sum_{i<n}(D\mathcal A_H(e_n))_{in}\partial_i\bar\delta(x') +O(\bar\delta(x')^{1-p}).
\]
Here $D\mathcal A_H(e_n)e_n=(p-1)c_H^{p-1}\nabla H(e_n)$. If $b\ne0$, the first term has order $\bar\delta(x')^{1/2-p}$ along $x'=\sqrt\eps\,e$ whenever $b\cdot\mathsf G e\ne0$.

\section{The touching limit and the potential difference}\label{sec3}

In the adapted coordinates of Lemma~\ref{shgeo}, the threshold for a common potential at contact is the same as in the isotropic case \cite[Theorems~2.4 and~2.5]{DYZ}. We determine the limit of $C_1-C_2$ for $p<p_c$ by strong convergence and its leading term for $p\ge p_c$ by the flux balance.

\subsection{Admissible potentials at contact}

For all sufficiently small $\eps\ge0$, set
\[
\mathcal K_\eps =\left\{w\in W^{1,p}(D):w=\varphi\text{ on }\partial D,\ \nabla w=0\text{ a.e. in }D_1^\eps\cup D_2^\eps\right\}.
\]
For the variations and the energy, put
\[
\mathcal V_\eps=\{\eta\in W^{1,p}_0(D):\nabla\eta=0\ \text{a.e. in }D_1^\eps\cup D_2^\eps\}, \qquad I(w)=\frac1p\int_D H(\nabla w)^p\,dx .
\]
Choose an extension $w_*\in W^{1,p}(D)$ of $\varphi$ supported in a fixed collar of $\partial D$ disjoint from the inclusions for all small $\eps\ge0$. Then $\mathcal K_\eps=w_*+\mathcal V_\eps$.

\begin{prop}
For all small $\eps\ge0$, $I$ has a unique minimizer $u_\eps$ on $\mathcal K_\eps$, characterized by
\begin{equation}\label{var}
\int_D\mathcal A_H(\nabla u_\eps)\cdot\nabla\eta\,dx=0 \qquad(\eta\in\mathcal V_\eps).
\end{equation}
It satisfies
\begin{equation}\label{maxb}
\min_{\partial D}\varphi\le u_\eps\le\max_{\partial D}\varphi \quad\text{a.e. in }D,\qquad \int_D|\nabla u_\eps|^p\,dx\le C.
\end{equation}
For $\eps>0$, $u_\eps$ is the constant extension of the solution of \eqref{prob}. In particular, $|C_1-C_2|\le\osc_{\partial D}\varphi$.
\end{prop}

\begin{proof}
The class is weakly closed, and \eqref{strbd} and Poincar\'e's inequality give coercivity. The direct method and strict convexity give existence and uniqueness. For $\eta\in\mathcal V_\eps$, minimality gives
\[
0=\left.\frac{d}{dt}\right|_{t=0}I(u_\eps+t\eta)=\int_D\mathcal A_H(\nabla u_\eps)\cdot\nabla\eta\,dx.
\]
Conversely, \eqref{var} implies minimality by convexity. Truncation to the range between the two boundary extrema preserves admissibility and cannot increase $I$. Uniqueness and $I(u_\eps)\le I(w_*)$ give \eqref{maxb}. For positive gaps, interior tests yield the equation. The Dirichlet estimates of \cite{Lie88} give a continuous gradient up to each inclusion from the matrix. Integrating by parts with a cutoff equal to one near one inclusion and zero near the other gives the corresponding flux condition. Conversely, the equation and both flux conditions imply \eqref{var}.
\end{proof}

\begin{prop}\label{thr}
For $p\ge p_c$, every $w\in\mathcal K_0$ takes a common value on the inclusions. For $1<p<p_c$, every pair of values is admissible. In either case the variations belonging to $\mathcal V_\eps$ for all sufficiently small $\eps\ge0$ are dense in $\mathcal V_0$ in $W^{1,p}(D)$.
\end{prop}

\begin{proof}
If $w=U_i$ in $D_i^0$, integration on vertical segments and H\"older's inequality give
\[
|U_1-U_2|^p\int_{\rho<|x'|<R}\delta_{\rm touch}(x')^{1-p}\,dx' \le\int_{\Omega_R^0}|\partial_{x_n}w|^p\,dx,\qquad 0<\rho<R.
\]
The integral on the left is comparable to $\int_\rho^R r^{n-2p}\,dr$, which diverges as $\rho\downarrow0$ precisely for $p\ge p_c$.

Choose $\psi\in C_c^\infty(D)$ equal to one near both inclusions for every small gap. For $p<p_c$ we also construct a single $q$ equal to one on $D_1^\eps$ and zero on $D_2^\eps$ for all small $\eps\ge0$. Near the origin use the truncated interpolant
\[
q(x)=\min\left\{1,\max\left\{0,\frac{x_n+h_2(x')}{\delta_{\rm touch}(x')}\right\}\right\},\qquad x'\ne0 .
\]
On the axis take the continuous extension for $x_n\ne0$ and any value at the origin. By \eqref{afam}, points of the translated inclusions in this neighborhood lie above $h_1$ or below $-h_2$, respectively. Outside a smaller neighborhood of the origin the two compact sets swept out by the closed inclusions for $0\le\eps\le\eps_0$ are separated. A partition of unity thus joins the local formula to a smooth separator of compact support in $D$. The resulting function is locally Lipschitz off the origin and
\[
\int_{D\setminus\{0\}}|\nabla q|^p\,dx\le C+C\int_0^R r^{n-2p}\,dr<\infty .
\]
Since $q$ is bounded, the boundary term on removing a ball of radius $\rho$ in the distributional derivative is $O(\rho^{n-1})$. Thus $q\in W^{1,p}_0(D)$, and $w_*+U_2\psi+(U_1-U_2)q$ realizes the prescribed values.

From a variation in $\mathcal V_0$ subtract a multiple of $\psi$ and, when $p<p_c$, a multiple of $q$ so that the remainder $z$ vanishes in both inclusions. We claim that $z$ can be approximated by $C_c^\infty(\Omega^0)$ in $W^{1,p}(D)$. In the neck alone, replace $z$ by $\eta_r(x')z$, where $\eta_r$ vanishes for $|x'|\le r$, equals one for $|x'|\ge 2r$ and satisfies $|\nabla\eta_r|\le C/r$. Both face traces vanish, so on $A_r=\Omega_{2r}^0\setminus\overline{\Omega_r^0}$ we have
\[
\|z\|_{L^p(A_r)}\le Cr^2\|\partial_{x_n}z\|_{L^p(A_r)},\qquad \|z\nabla\eta_r\|_{L^p(A_r)}\le Cr\|\partial_{x_n}z\|_{L^p(A_r)}.
\]
The cutoffs converge in $W^{1,p}$ and have zero trace on the Lipschitz domain obtained by excising $\overline{\Omega_r^0}$ from $\Omega^0$. This proves the claim by smooth approximation. Each compactly supported test in $\Omega^0$ vanishes on both translated inclusions for all sufficiently small gaps, proving density.
\end{proof}

\subsection{Flux conditions at contact}

We need decay at contact when the inclusion values agree. The following proof adapts the thin-domain energy estimates of \cite{BLLY} and \cite[Lemma~2.1]{DYZ}.

\begin{lemma}
Let $w\in W^{1,p}(\Omega_R^\eps)\cap L^\infty(\Omega_R^\eps)$ solve $\Div\mathcal A_H(\nabla w)=0$ with constant traces $V_1,V_2$ on the two faces. For all small $\eps\ge0$ and $x\in\overline{\Omega_{R/4}^\eps}$, excluding the contact point when $\eps=0$, we have
\begin{equation}\label{rough}
|\nabla w(x)|\le C(\eps+|x'|^2)^{-1}\|w\|_{L^\infty(\Omega_R^\eps)}.
\end{equation}
If $V_1=V_2=0$, then
\begin{equation}\label{decay}
|w(x)|+|\nabla w(x)|\le Ce^{-c/(\sqrt\eps+|x'|)} \|w\|_{L^p(\Omega_R^\eps\setminus\Omega_{\frac{R}{2}}^\eps)} .
\end{equation}
\end{lemma}

\begin{proof}
Put $d=\delta(x')$ for $\eps>0$ and $d=\delta_{\rm touch}(x')$ for $\eps=0$. Set $f(y)=w(x'+dy',dy_n)$. Over $|y'|<2$ the rescaled faces $g_i(x'+dy')/d$ satisfy the hypotheses of Lemma~\ref{reg} by \eqref{gapex} and \eqref{igpi}, after decreasing $R$ and $\eps$ if necessary. The equation is unchanged, so Lemma~\ref{reg}\textup{(i)} gives \eqref{rough}.

Suppose now that both traces vanish. Write $E(s)=\int_{\Omega_s^\eps}|\nabla w|^p\,dx$. For $0<t<s\le R$, test with $\eta^p w$, where $\eta=\eta(x')$ equals one on $|x'|\le t$, vanishes near $|x'|=s$ and satisfies $|\nabla\eta|\le C/(s-t)$. At contact this test is justified by the cutoff argument of Proposition~\ref{thr}. By \eqref{strbd}, Young's inequality and the one-dimensional Poincar\'e inequality,
\[
E(t)\le\frac{C}{(s-t)^p}\int_{\Omega_s^\eps\setminus\Omega_t^\eps}|w|^p\,dx \le C\left(\frac{\eps+s^2}{s-t}\right)^p\big(E(s)-E(t)\big).
\]
For $0<r\le R/2$ with $r\ge\sqrt\eps$, take consecutive radii $r-jr^2$ down to $j=\lfloor1/(2r)\rfloor$. Here $\eps+s^2\le 2r^2$ and $s-t=r^2$, so $E(t)\le\vartheta E(s)$ for a fixed $\vartheta<1$. The first inequality with $t=R/2$ and $s=R$ then gives
\[
E\bigl(\tfrac{r}{2}\bigr)\le Ce^{-c/r}E\bigl(\tfrac{R}{2}\bigr) \le Ce^{-c/r}\|w\|_{L^p(\Omega_R^\eps\setminus\Omega_{\tfrac{R}{2}}^\eps)}^p .
\]

On the rescaled domains $Q_s$ of Lemma~\ref{reg} we have
\[
\|f\|_{L^\infty(Q_1)}+\|\nabla f\|_{L^\infty(Q_1)}\le C\|f\|_{L^p(Q_2)}.
\]
Indeed, testing with $\eta^p f|f|^{m-p}$ for $m\ge p$ gives $\|\nabla(\eta|f|^{m/p})\|_{L^p}\le C\||f|^{m/p}\nabla\eta\|_{L^p}$, with $C$ independent of $m$ since $m/(m-p+1)\le p$. Sobolev's inequality after extension by zero gives, for a fixed $\chi>1$ and $3/2\le t<s\le2$,
\[
\|f\|_{L^{m\chi}(Q_t)} \le \left(\frac{C}{s-t}\right)^{p/m}\|f\|_{L^m(Q_s)}.
\]
Iterating with $m=p\chi^j$ and radii $3/2+2^{-j-1}$ gives the supremum bound on $Q_{3/2}$. The interior and boundary estimates in the proof of Lemma~\ref{reg}\textup{(i)}, applied on patches in $Q_{3/2}$ meeting at most one face, give the gradient bound on $Q_1$. For $\sigma=\sqrt\eps+|x'|\le R/8$ take $r=4\sigma$. Since $C^{-1}\sigma^2\le d\le C\sigma^2$, the patch corresponding to $Q_2$ lies in $\Omega_{r/2}^\eps$. Scaling back and using Poincar\'e's inequality on vertical segments gives
\[
|w(x)|+|\nabla w(x)|\le Cd^{-n/p}E\bigl(\tfrac{r}{2}\bigr)^{1/p}.
\]
The exponential absorbs $d^{-n/p}$. For $\sigma>R/8$ the patch lies in $\Omega_{R/2}^\eps$ and $d$ is bounded below, so the bound for $E(R/2)$ suffices.
\end{proof}

For $w\in\mathcal K_0$ solving the equation in $\Omega^0$, let $U_i=w|_{D_i^0}$ and write
\[
F_i(w)=\int_{\partial D_i^0}\mathcal A_H(\nabla w)\cdot\nu\,\dd S ,
\]
where $\nu$ points into the matrix.

\begin{theorem}\label{limv}
The two fluxes are absolutely convergent. Such a $w$ is the touching minimizer if and only if
\[
\bigl[U_1=U_2,\ F_1(w)+F_2(w)=0\bigr]\quad(p\ge p_c)\quad\text{or}\quad F_1(w)=F_2(w)=0\quad(1<p<p_c),
\]
according to the value of $p$.
\end{theorem}

\begin{proof}
Let $m$ and $M$ be the minimum and maximum of $\{U_1,U_2\}\cup\varphi(\partial D)$. Both $(w-M)^+$ and $(m-w)^+$ vanish on the inclusions and on $\partial D$. By the approximation argument of Proposition~\ref{thr} they are valid tests, so \eqref{homog} gives boundedness of $w$. For $p<p_c$, \eqref{rough} bounds the absolute flux on either face over $|x'|<r$ by $C\int_0^r t^{n-2p}\,dt$ and on the lateral cut $|x'|=r$ by $Cr^{n+2-2p}$, since the cut has area $O(r^n)$. For $p\ge p_c$, Proposition~\ref{thr} and \eqref{decay} applied to $w-U_1$ give exponential decay of the gradient. These estimates justify integration by parts after excising $\overline{\Omega_r^0}$ and passing to the limit. In particular, for each of the bounded variations $\eta=\psi$ and, if $p<p_c$, $\eta=q$, we have
\[
\int_D\mathcal A_H(\nabla w)\cdot\nabla\eta\,dx =-\sum_{i=1}^2\eta|_{D_i^0}\,F_i(w).
\]
For $\eta\in C_c^\infty(\Omega^0)$ the left side vanishes by the equation. By the density proved in Proposition~\ref{thr}, testing in addition with $\psi$ and, when available, $q$ is equivalent to stationarity on all of $\mathcal V_0$. This proves both characterizations.
\end{proof}

\subsection{Strong convergence}

\begin{theorem}\label{conv}
As $\eps\downarrow0$, for some $\beta\in(0,1)$,
\begin{equation}\label{sconv}
u_\eps\longrightarrow u_0 \quad\text{in }W^{1,p}(D)\ \text{and in } C^{1,\beta}(K')\ \text{for each }K'\Subset\Omega^0, \qquad C_i\longrightarrow U_i=u_0|_{D_i^0}.
\end{equation}
For each compact $K\subset\partial D_i^0\setminus\{0\}$ and each fixed $0<r\le R$,
\begin{equation}\label{bconv}
\sup_{x\in K}\left| \nabla u_\eps\left(x+(-1)^{i+1}\frac{c_H\eps}{2}e_n\right) -\nabla u_0(x)\right|\longrightarrow0 ,\qquad \|\nabla u_\eps\|_{L^\infty(\Omega^\eps\setminus\Omega_r^\eps)}\le C_r .
\end{equation}
\end{theorem}

\begin{proof}
By \eqref{maxb}, any sequence has a subsequence converging weakly in $W^{1,p}(D)$ and strongly in $L^p(D)$ to some $u_*$. Each compact subset of $D_i^0$ eventually lies in $D_i^\eps$. Averaging first on a fixed interior ball and then exhausting $D_i^0$ gives $C_i\to u_*|_{D_i^0}$ and $u_*\in\mathcal K_0$. By Proposition~\ref{thr} we can choose $\eta_j\to u_0-w_*$ in $W^{1,p}(D)$ with $\eta_j\in\mathcal V_\eps$ for all sufficiently small $\eps$, depending on $j$. Weak lower semicontinuity and minimality give
\[
I(u_*)\le\liminf_{\eps\downarrow0}I(u_\eps) \le\limsup_{\eps\downarrow0}I(u_\eps)\le I(w_*+\eta_j)
\]
along the subsequence. Letting $j\to\infty$ gives $u_*=u_0$ by uniqueness and $I(u_\eps)\to I(u_0)$. These conclusions hold for the full family.

Away from contact, \eqref{maxb} and the interior and boundary estimates \cite{Toik84,Lie88} give uniform local $C^{1,\alpha}$ bounds. Near the outer boundary we use the fixed $C^2$ datum. Near $K\subset\partial D_i^0\setminus\{0\}$ we translate as in \eqref{bconv} and subtract $C_i$, obtaining zero boundary values on a fixed patch. Compactness in $C^{1,\beta}$ for $0<\beta<\alpha$ and the interior limit identify the boundary gradients. A finite covering gives the last bound in \eqref{bconv}. The extended gradients consequently converge almost everywhere in $D$, including in the interiors of the limiting inclusions. Since the integrals of $H(\nabla u_\eps)^p$ converge to the integral of their pointwise limit, these densities converge in $L^1(D)$ by Scheff\'e's lemma. By \eqref{strbd} the functions $|\nabla u_\eps-\nabla u_0|^p$ are uniformly integrable. Vitali's theorem now gives strong convergence in \eqref{sconv}.
\end{proof}

\subsection{Boundary gradient estimates}

To evaluate the flux near contact, we first estimate the normal derivative on each face. In the adapted coordinates set
\[
E=u-C_2-(C_1-C_2) v,\qquad \mathfrak L=\delta(x')v(1-v).
\]
We use the barriers of \cite[(3.2) and Theorem~3.1]{LZZ}, which agree with $u$ on both faces. Their use here depends on the mixed coefficients of the anisotropic operator. Where $|C_1-C_2|/\delta(x')$ is large, the factor $O(\sqrt{\delta(x')})$ in \eqref{estih} compensates for the extra factor $\delta(x')^{-1/2}$ in $v_{in}$ relative to $v_{ij}$, $i,j<n$.

\begin{theorem}\label{barr}
There exist $R>0$ and $\mathcal C>0$, independent of $\eps$, such that for $x\in\Omega_{2R}$ and $i=1,2$, with traces taken from the matrix side,
\begin{equation}\label{bcomp}
|E(x)|\le\mathcal C\mathfrak L(x)\le\frac{\mathcal C\delta(x')}{4},\qquad \left|\partial_n u(x',g_i(x'))-\frac{C_1-C_2}{\delta(x')}\right|\le\mathcal C,\quad |\nabla E(x',g_i(x'))|\le C.
\end{equation}
\end{theorem}

Define the barriers
\[
w_\pm=C_2+(C_1-C_2)v\pm\mathcal C\mathfrak L.
\]
We choose the neck radius independently of $\mathcal C$ so that we can later increase $\mathcal C$ to order the traces on the lateral boundary.

\begin{lemma}\label{subsp}
There are $r_*>0$, $\eps_*>0$ and $C_*>0$ such that, for $0<r\le r_*$, $0<\eps\le\eps_*$ and $\mathcal C\ge C_*(1+|C_1-C_2|)$,
\[
\Div\mathcal A_H(\nabla w_+)\le0,\qquad \Div\mathcal A_H(\nabla w_-)\ge0\qquad\text{weakly in }\Omega_r.
\]
\end{lemma}

\begin{proof}
Write $d_\eps=C_1-C_2$ and put $\alpha_i=(g_2)_i(x')+v(x)\delta_i(x')$ for $i<n$. Since $v_i=-\alpha_i/\delta(x')$, direct differentiation gives, for $i,j<n$,
\[
\begin{gathered}
\mathfrak L_n=1-2v,\qquad \mathfrak L_{nn}=-\tfrac{2}{\delta(x')},\qquad \mathfrak L_{in}=\tfrac{2\alpha_i}{\delta(x')},\\
\mathfrak L_i=(2v-1)(g_2)_i+v^2\delta_i(x'),\qquad \mathfrak L_{ij}=(2v-1)(g_2)_{ij}+v^2\delta_{ij}(x')-\tfrac{2\alpha_i\alpha_j}{\delta(x')} .
\end{gathered}
\]
By \eqref{igpi}, $|\alpha_i|\le C\sqrt{\delta(x')}$, so
\[
|D'\mathfrak L|\le C\sqrt{\delta(x')},\qquad |D'^2\mathfrak L|\le C,\qquad |D'\partial_n\mathfrak L|\le C\delta(x')^{-1/2}.
\]
At a point where $\nabla w_\pm\ne0$, put $P=P_H(\nabla w_\pm)$. The bounds $\lambda_* I\le P\le\Lambda_* I$ give
\begin{equation}\label{Lcont}
P:D^2\mathfrak L\le-\frac{2\lambda_*}{\delta(x')}+C(\delta(x')^{-1/2}+1) \le-\frac{\lambda_*}{\delta(x')}
\end{equation}
when $r_*,\eps_*$ are small. All constants in these bounds are independent of $\mathcal C$.

To estimate $d_\eps P:D^2v$, we distinguish two cases. If $|d_\eps|\ge4\mathcal C\delta(x')$, then
\[
|\partial_n w_\pm|\ge\frac{|d_\eps|}{\delta(x')}-\mathcal C \ge\frac{3|d_\eps|}{4\delta(x')},\qquad |D'w_\pm|\le C\left(\frac{|d_\eps|}{\sqrt{\delta(x')}}+\mathcal C\sqrt{\delta(x')}\right) \le C\frac{|d_\eps|}{\sqrt{\delta(x')}} .
\]
Hence $|P_{in}|\le C\sqrt{\delta(x')}$ for $i<n$ by \eqref{estih}, for either sign of $d_\eps$. Since $v_{nn}=0$, \eqref{vder} gives
\[
|d_\eps P:D^2v| \le C|d_\eps|(\delta(x')^{-1}+\sqrt{\delta(x')}\,\delta(x')^{-3/2}) \le \tfrac{C|d_\eps|}{\delta(x')} .
\]
If $|d_\eps|<4\mathcal C\delta(x')$, no lower bound on $|\partial_n w_\pm|$ is needed. The uniform bound on $P$ gives
\[
|d_\eps P:D^2v|\le C|d_\eps|(\delta(x')^{-1}+\delta(x')^{-3/2}) \le C\mathcal C(1+\delta(x')^{-1/2}).
\]
Choose $C_*$ large in the first estimate and decrease $r_*,\eps_*$ in the second. Then both bounds are at most $\lambda_*\mathcal C/(2\delta(x'))$. In view of \eqref{Lcont},
\[
\pm P:D^2 w_\pm =\pm d_\eps P:D^2v+\mathcal C P:D^2\mathfrak L \le-\frac{\lambda_*\mathcal C}{2\delta(x')}.
\]

We justify the weak inequalities across the critical sets. Fix $\eps>0$ and write $w=w_\pm$ with corresponding signs. Along each vertical segment,
\[
\partial_n w=\frac{d_\eps}{\delta(x')}\pm\mathcal C(1-2v),\qquad \partial_{nn}w=\mp\frac{2\mathcal C}{\delta(x')} .
\]
Thus $\{\nabla w=0\}$ has measure zero. For $1<p<2$, $|\nabla w|^{p-2}\le|\partial_n w|^{p-2}$ almost everywhere and
\begin{equation}\label{criticalint}
\int_{g_2(x')}^{g_1(x')}|\partial_n w|^{p-2}\,\dd x_n =\frac{\delta(x')}{2\mathcal C} \int_{\frac{d_\eps}{\delta(x')}-\mathcal C}^{\frac{d_\eps}{\delta(x')}+\mathcal C}|t|^{p-2}\,\dd t \le\frac{\delta(x')\,\mathcal C^{p-2}}{p-1}.
\end{equation}
Indeed the integral over an interval of fixed length is largest when the interval is centered at zero.

Choose a smooth cutoff $\chi$ equal to zero on $[0,1]$ and to one on $[2,\infty)$, and set $A_\tau(\xi)=\chi(|\xi|/\tau)\mathcal A_H(\xi)$. By \eqref{strbd}, on the annulus $\tau\le|\xi|\le2\tau$ the differentiated cutoff contributes at most $C\tau^{-1}|\xi|^{p-1}$. Hence $|DA_\tau(\xi)|\le C|\xi|^{p-2}$ for $\xi\ne0$, uniformly in $\tau$. The function $D^2w$ is locally bounded for fixed $\eps$. Thus $DA_\tau(\nabla w):D^2w$ has a locally integrable majorant by \eqref{criticalint} if $p<2$, and by local boundedness if $p\ge2$. For $0\le\eta\in C_c^\infty(\Omega_r)$, integration by parts followed by dominated convergence gives
\[
\pm\int_{\Omega_r}\mathcal A_H(\nabla w)\cdot\nabla\eta\,\dd x =\mp\int_{\Omega_r\cap\{\nabla w\ne0\}} \eta H(\nabla w)^{p-2} P_H(\nabla w):D^2w\,\dd x\ge0 .
\]
This proves the lemma.
\end{proof}

\begin{proof}[Proof of Theorem~\ref{barr}]
Fix $0<r\le r_*$ and use the uniform bound in \eqref{bconv} with radius $r/2$. By boundary regularity, $|\nabla u|\le M_r$ on the closed vertical segments over $|x'|=r$, uniformly in $\eps$. Integration on such a segment gives $|C_1-C_2|\le M_r\delta(x')$. Hence $|\partial_n E|\le2M_r$ there. Integrating from both endpoints, where $E=0$, yields
\[
|E|\le 2M_r\delta(x')\min\{v,1-v\}\le 4M_r\mathfrak L .
\]
Choose $\mathcal C=\max\{C_*(1+\osc_{\partial D}\varphi),4M_r\}$. Then $w_-\le u\le w_+$ on the lateral boundary, with equality on the two faces. Lemma~\ref{subsp} and weak comparison give the same ordering throughout $\Omega_r$. For $0<h<\delta(x')$ we have
\[
\mathfrak L(x',g_1(x')-h)=\mathfrak L(x',g_2(x')+h) =h\left(1-\tfrac{h}{\delta(x')}\right) .
\]
Dividing the bound for $|E|$ by $h$ and letting $h\downarrow0$ gives $|\partial_n E|\le\mathcal C$ on both faces. The matrix-side gradient is continuous up to each face for fixed $\eps$. Differentiating the zero trace there gives
\[
\nabla E(x',g_i(x'))= \left(\partial_n u(x',g_i(x'))-\frac{C_1-C_2}{\delta(x')}\right)(-D'g_i(x'),1).
\]
Taking $2R=r$ proves \eqref{bcomp}.
\end{proof}

\subsection{Asymptotics of the potential difference}

We keep the radius of the upper boundary cap fixed as the gap closes. The regular term in the balance \eqref{ineq} converges to the negative of the flux through the touching cap. The singular term therefore recovers the flux through the entire touching inclusion.

\begin{theorem}\label{Dju}
The potential difference satisfies
\begin{equation}\label{Expd}
 C_1-C_2=\begin{cases}
 \kap(\eps)(\mathsf A_{\mathsf F_0}+o(1)),& p\ge p_c,\\
 U_1-U_2+o(1),&1<p<p_c,
 \end{cases}
\end{equation}
where $\mathsf A_{\mathsf F_0}$ is defined in Theorem~\ref{main}.
\end{theorem}

\begin{proof}
The second assertion follows from Theorem~\ref{conv}. For $p\ge p_c$, write $d_\eps=C_1-C_2$. Then $d_\eps\to0$. Fix $0<\rho<R$, let $m=n-1$, and write
\[
\mathfrak a(t)=\sgn(t)|t|^{p-1},\qquad W(x')=H(-D'h_1(x'),1)^p,\qquad \mathsf I_\eps=\int_{B'_\rho}W(x')\delta(x')^{1-p}\,dx' .
\]
Here $W=c_H^p+O(|x'|^2)$ by \eqref{adid}, and $W$ is bounded above and below by positive constants. On $\Gamma_\rho^+$ the gradient is $u_n(-D'h_1,1)$, while the oriented surface element pointing into the matrix is $(D'h_1,-1)\,dx'$. In fact, with $\xi=(-D'h_1,1)$, the flux per unit $dx'$ is
\[
-\mathcal A_H(u_n\xi)\cdot\xi=-\mathfrak a(u_n)H(\xi)^p =-W\mathfrak a(u_n)
\]
by \eqref{homog}, with the same identity at $u_n=0$. The zero flux on $\partial D_1^\eps$ gives
\begin{equation}\label{ineq}
\int_{\partial D_1^\eps\setminus\Gamma_\rho^+} \mathcal A_H(\nabla u)\cdot\nu\,dS =\mathfrak a(d_\eps)\mathsf I_\eps+\int_{B'_\rho}WR_\eps\,dx',
\end{equation}
where
\[
R_\eps(x')=\mathfrak a\left(\tfrac{d_\eps}{\delta(x')}+\partial_n E(x',g_1(x'))\right)-\mathfrak a\left(\tfrac{d_\eps}{\delta(x')}\right).
\]

Set $K_\rho=\partial D_1^0\setminus\Gamma_\rho^{+,0}$ and denote the flux through $\Gamma_\rho^{+,0}$ by
\[
F_\rho^0=-\int_{B'_\rho} W(x')\mathfrak a\big(\partial_n u_0(x',h_1(x'))\big)\,\dd x'.
\]
This integral is absolutely convergent by Theorem~\ref{limv}. The integration surface on the left of \eqref{ineq} is exactly $K_\rho+(c_H\eps/2)e_n$. Combining the boundary convergence in \eqref{bconv} with the invariance of the flux under $T$ established in Lemma~\ref{shgeo}, we obtain
\begin{equation}\label{outerlim}
\int_{\partial D_1^\eps\setminus\Gamma_\rho^+} \mathcal A_H(\nabla u)\cdot\nu\,\dd S\longrightarrow\mathsf F_0-F_\rho^0 .
\end{equation}

To control the integral of $WR_\eps$ at the origin, put $X_\eps=|\mathfrak a(d_\eps)|\mathsf I_\eps$. For $1<p\le2$, the $(p-1)$-H\"older continuity of $\mathfrak a$ and \eqref{bcomp} give $|R_\eps|\le C$. For $p>2$ the mean value theorem and the same boundary estimate give
\[
|R_\eps|\le C\left(1+\left|\tfrac{d_\eps}{\delta(x')}\right|^{p-2}\right).
\]
For $p>2$ and any measurable $A\subset B'_\rho$, H\"older's inequality for $W\,dx'$ with exponents $(p-1)/(p-2)$ and $p-1$ gives
\[
\int_A W\left|\tfrac{d_\eps}{\delta(x')}\right|^{p-2}\,\dd x' \le\left(\int_A W\,\dd x'\right)^{1/(p-1)} \left(\int_A W\left|\tfrac{d_\eps}{\delta(x')}\right|^{p-1}\,\dd x'\right)^{(p-2)/(p-1)} .
\]
The last integral is at most $X_\eps$, and $W$ is bounded. This proves the first inequality below. The second follows from \eqref{ineq} and \eqref{outerlim} for all $p\ge p_c$.
\begin{equation}\label{UIcap}
\int_A W|R_\eps|\,\dd x' \le C\big(|A|+|A|^{1/(p-1)}X_\eps^{(p-2)/(p-1)}\big)\quad(p>2),\qquad X_\eps\le C_\rho+\int_{B'_\rho}W|R_\eps|\,\dd x'.
\end{equation}
For $p>2$, taking $A=B'_\rho$ in \eqref{UIcap} gives $X_\eps\le C_\rho(1+X_\eps^{(p-2)/(p-1)})$. The exponent is strictly less than one, so $X_\eps$ is bounded. For $p\le2$ this follows directly from the second inequality and $|R_\eps|\le C$. Returning to arbitrary $A$ now proves uniform integrability of $WR_\eps$ for every $p\ge p_c$.

For $x'\ne0$, $d_\eps/\delta(x')\to0$ and the boundary convergence in \eqref{bconv} applies at $(x',h_1(x'))$. Hence $R_\eps(x')\to\mathfrak a(\partial_n u_0(x',h_1(x')))$. Vitali's theorem gives the first limit below. Subtracting it from \eqref{outerlim} in the balance \eqref{ineq} gives the second.
\begin{equation}\label{fluxlimit}
\int_{B'_\rho} WR_\eps\,\dd x'\longrightarrow -F_\rho^0 ,\qquad \mathfrak a(d_\eps)\mathsf I_\eps\longrightarrow (\mathsf F_0-F_\rho^0)-(-F_\rho^0)=\mathsf F_0 .
\end{equation}
The cancellation holds for each fixed $\rho$. In \cite[Lemmas~3.4--3.6]{LZZ} the cap radius tends to zero after the gap closes.

It remains to evaluate $\mathsf I_\eps$. Write
\[
s=c_H\eps,\qquad Q(x')=\tfrac12(x')^{\mathsf T}\mathsf G x',\qquad J_s=\int_{B'_\rho}(s+Q(x'))^{1-p}\,dx'.
\]
Since $Q(x')\ge c|x'|^2$, \eqref{gapex} gives
\[
\left|\frac{\delta(x')}{s+Q(x')}-1\right|\le C\frac{|x'|^{2+\gamma}}{s+Q(x')}\le C|x'|^\gamma,\qquad W(x')\left(\frac{\delta(x')}{s+Q(x')}\right)^{1-p}=c_H^p+O(|x'|^\gamma)
\]
uniformly in $\eps$. Since $J_s\to\infty$ for $p\ge1+m/2$ and its integral outside any fixed neighborhood of zero stays bounded, $\mathsf I_\eps/J_s\to c_H^p$.

With $x'=\sqrt{2s}\,\mathsf G^{-1/2}z$, the transformed ball $G_s$ lies between balls of radii $c_\rho/\sqrt{s}$ and $C_\rho/\sqrt{s}$. Hence
\[
J_s=\frac{2^{m/2}s^{p_c-p}}{\sqrt{\det\mathsf G}} \int_{G_s}(1+|z|^2)^{1-p}\,dz .
\]
If $p>p_c$, the integrand is integrable on $\R^m$, with integral
\[
\frac{|\mathbb S^{m-1}|}{2}\int_0^\infty t^{m/2-1}(1+t)^{1-p}\,dt =\frac{\pi^{m/2}\Gamma(p-p_c)}{\Gamma(p-1)}.
\]
If $p=p_c$, the radial integrand is $r^{-1}+O(r^{-3})$ at infinity. Integration over the two bounding balls gives $\tfrac12|\mathbb S^{m-1}|\,|\log s|+O_\rho(1)$ in either case. Since $c_H^p s^{p_c-p}\eps^{p-p_c}=c_H^{p_c}$ for $p>p_c$ and $|\log s|/|\log\eps|\to1$ for $p=p_c$, these asymptotics and $\mathsf I_\eps/J_s\to c_H^p$ give
\begin{equation}\label{glim}
J_s\sim\frac{1}{K_{p,n}\sqrt{\det\mathsf G}} \begin{cases} s^{p_c-p},&p>p_c,\\ |\log s|,&p=p_c, \end{cases}\qquad \kap(\eps)^{p-1}\mathsf I_\eps \longrightarrow \frac{c_H^{(n+1)/2}}{K_{p,n}\sqrt{\det\mathsf G}} .
\end{equation}
Combining the flux limit in \eqref{fluxlimit} with the asymptotic formula for $\mathsf I_\eps$ in \eqref{glim} gives
\[
\mathfrak a\left(\frac{d_\eps}{\kap(\eps)}\right)=\frac{\mathfrak a(d_\eps)\mathsf I_\eps}{\kap(\eps)^{p-1}\mathsf I_\eps}\longrightarrow \frac{K_{p,n}\sqrt{\det\mathsf G}}{c_H^{(n+1)/2}}\,\mathsf F_0 .
\]
Applying the continuous inverse $s\mapsto\sgn(s)|s|^{1/(p-1)}$ proves \eqref{Expd}, including the case $\mathsf F_0=0$.
\end{proof}

\section{Energy iteration and the gradient expansion}\label{sec4}

In this section we use an energy iteration to retain the factor $|C_1-C_2|$ in the gradient error. The pointwise estimate \eqref{bcomp} gives only $|E|/\delta(x')\le C$. We interpolate this bound with the rescaled $C^{1,\alpha}$ estimate to obtain nondegeneracy. The iteration then exploits the zero traces of $E$ to control its mean energy on every tangential scale between the thickness and a fixed small multiple of its square root.

\begin{theorem}\label{sharp}
For every $p>1$ there are constants $C>0$ and $\theta\in(0,1)$, independent of $\eps$, such that $E=u-C_2-(C_1-C_2) v$ satisfies
\begin{equation}\label{errq}
\|\nabla E\|_{L^\infty(\Omega_R)}\le C,\qquad |\nabla E(x)|\le C|C_1-C_2|\quad\bigl(x\in\Omega_R,\ \delta(x')\le\theta|C_1-C_2|\bigr).
\end{equation}
\end{theorem}

\subsection{The rescaled equation}

Keep the constant in \eqref{bcomp} fixed as we decrease $R$, and take $0<\eps\le R^2$. Fix $x_0\in\Omega_R$ in the adapted coordinates. With $\delta_0=\delta(x_0')$ as the unit of length, introduce the local coordinates $y$ by
\[
x=(x_0'+\delta_0 y',\delta_0 y_n),\qquad \beta_i(y')=\delta_0^{-1}g_i(x_0'+\delta_0 y'),\qquad \sigma(y')=\beta_1(y')-\beta_2(y').
\]
Write
\[
\mathcal Q_r=\{y: |y'|<r,\ \beta_2(y')<y_n<\beta_1(y')\},\qquad L=\frac{\ell}{\sqrt{\delta_0}}.
\]
For a fixed small $\ell>0$ the image of $\mathcal Q_{2L}$ lies in $\Omega_{2R}$ and
\begin{equation}\label{scalegeom}
\tfrac12\le\sigma(y')=\frac{\delta(x_0'+\delta_0 y')}{\delta_0}\le2 \qquad (|y'|\le2L).
\end{equation}
Indeed, $\eps\le R^2$ gives $\sqrt{\delta_0}\le CR$ by \eqref{gapex}, and $|x'-x_0'|\le2\ell\sqrt{\delta_0}$ gives $|\sqrt{\sigma(y')}-1|\le C\ell$ by \eqref{igpi}. We fix $\ell$ first and then take $R$ small enough that $L\ge8$ throughout $\Omega_R$. Since the two graphs lie on opposite sides of $y_n=0$, $|\beta_i|\le2$. Scaling gives, on $B'_{2L}$,
\begin{equation}\label{betasc}
|D\beta_i|\le C\sqrt{\delta_0},\qquad |D^2\beta_i|\le C\delta_0,\qquad [D^2\beta_i]_{C^{0,\gamma}}\le C\delta_0^{1+\gamma}.
\end{equation}

The rescaled profile, remainder and change of variables satisfy
\begin{equation}\label{scaledE}
q(y)=v(x)=\frac{y_n-\beta_2(y')}{\sigma(y')},\quad \widehat E(y)=\frac{E(x)}{\delta_0},\quad \nabla_y\widehat E(y)=\nabla_x E(x),\quad \dd x=\delta_0^n\,\dd y.
\end{equation}
By \eqref{bcomp} and \eqref{scalegeom},
\begin{equation}\label{barrf}
\|\widehat E\|_{L^\infty(\mathcal Q_{2L})}\le C_b,\qquad \widehat E=0\quad\text{on both graph faces}.
\end{equation}
Unless otherwise indicated, derivatives on the rescaled slab are taken with respect to $y$. Write $A=D\mathcal A_H$ off the origin throughout the linearization and energy iteration.

\begin{lemma}\label{scal}
For the exponent $\alpha$ in Lemma~\ref{reg} we have
\begin{equation}\label{qeq}
\|\Div\mathcal A_H(\nabla q)\|_{L^\infty(\mathcal Q_{2L})} +\|\Div\mathcal A_H(\nabla q)\|_{C^{0,\alpha}(\overline{\mathcal Q_2})} \le C\delta_0 .
\end{equation}
At the reference point $x_0$ in the adapted coordinates,
\begin{equation}\label{qbd}
|\nabla_x u(x_0)|+|\nabla_x E(x_0)|\le C\left(1+\frac{|C_1-C_2|}{\delta_0}\right).
\end{equation}
\end{lemma}

\begin{proof}
By homogeneity, $\Div_y\mathcal A_H(\nabla_y q)=\delta_0^p\Div_x\mathcal A_H(\nabla_x v)$. Thus \eqref{vv-pl} and \eqref{scalegeom} give the first bound in \eqref{qeq}. For the H\"older estimate differentiate $\sigma q=y_n-\beta_2$. For $i,j<n$,
\[
q_n=\sigma^{-1},\quad q_{nn}=0,\quad q_{in}=-\tfrac{\sigma_i}{\sigma^2},\quad \sigma q_i=-(\beta_2)_i-q\sigma_i,\quad \sigma q_{ij}=-(\beta_2)_{ij}-q\sigma_{ij}-q_i\sigma_j-q_j\sigma_i .
\]
On the full slab, $|D'q|+|D'q_n|\le C\sqrt{\delta_0}$ and $|D'^2q|\le C\delta_0$. On $B'_2$, $\sigma(0)=1$ and \eqref{betasc} also give $\|\sigma-1\|_{C^{0,\alpha}}\le C\sqrt{\delta_0}$. The identities above and the product estimate in $C^{0,\alpha}$ therefore give, with all norms taken on $\overline{\mathcal Q_2}$,
\[
\|\nabla q-e_n\|_{C^{0,\alpha}}+\|D'q_n\|_{C^{0,\alpha}}\le C\sqrt{\delta_0}, \qquad \|D'^2q\|_{C^{0,\alpha}}\le C\delta_0.
\]
Since $A$ is locally Lipschitz away from zero and $A_{in}(e_n)=0$ for $i<n$,
\[
\|A(\nabla q)\|_{C^{0,\alpha}}\le C,\qquad \|A_{in}(\nabla q)\|_{C^{0,\alpha}}\le C\sqrt{\delta_0}\quad (i<n).
\]
In the identity
\[
\Div\mathcal A_H(\nabla q) =\sum_{i,j<n}A_{ij}(\nabla q)q_{ij} +2\sum_{i<n}A_{in}(\nabla q)q_{in},
\]
each mixed term is thus a product of two factors of order $\sqrt{\delta_0}$ in $C^{0,\alpha}$. This proves \eqref{qeq}.

The function $u(x)-C_2=(C_1-C_2) q+\delta_0\widehat E$, viewed as a function of $y$, solves the homogeneous equation and has constant face values. Its supremum norm is at most $|C_1-C_2|+C_b\delta_0$. Lemma~\ref{reg}\textup{(i)} on $\mathcal Q_2$ and scaling back give \eqref{qbd}.
\end{proof}

\subsection{Nondegeneracy on the larger slab}

Suppose that $\delta_0\le\theta|C_1-C_2|$, so that $C_1\ne C_2$. Put
\[
U(y)=\frac{u(x)-C_2}{C_1-C_2},\qquad z=U-q=\frac{\delta_0}{C_1-C_2}\widehat E,\qquad \Xi_t=\nabla q+t\nabla z\quad(0\le t\le1).
\]
The homogeneity in \eqref{homog} gives $\Div\mathcal A_H(\nabla U)=0$ for either sign of $C_1-C_2$.

\begin{lemma}\label{ndeg}
For some fixed $\theta\in(0,1)$, if $\delta_0\le\theta|C_1-C_2|$, then
\begin{equation}\label{Xibd}
(\Xi_t)_n\ge\tfrac14,\qquad |\Xi_t|\le 3 \quad\text{on }\overline{\mathcal Q_{L+1}},\qquad 0\le t\le1 .
\end{equation}
In $\mathcal Q_{L+1}$ the rescaled remainder $\widehat E$ solves
\begin{equation}\label{fm}
\Div(M\nabla\widehat E)=f,\qquad M=\int_0^1 A(\Xi_t)\,\dd t,\qquad f=-\frac{C_1-C_2}{\delta_0}\Div\mathcal A_H(\nabla q).
\end{equation}
There are constants $0<\lambda_0\le\Lambda_0$ independent of $\eps,x_0$ such that
\begin{equation}\label{chcf}
\lambda_0 I\le M\le\Lambda_0 I\quad\text{in }\mathcal Q_{L+1},\quad \|M\|_{C^{0,\alpha}(\overline{\mathcal Q_2})}\le C,\quad \|f\|_{L^\infty(\mathcal Q_{L+1})}+\|f\|_{C^{0,\alpha}(\overline{\mathcal Q_2})}\le C|C_1-C_2|.
\end{equation}
\end{lemma}

\begin{proof}
We apply the interpolation argument of \cite[Lemma~4.3]{LZZ} on translated patches of fixed radius. By \eqref{barrf},
\[
\|z\|_{L^\infty(\mathcal Q_{2L})}\le a:=\frac{C_b\delta_0}{|C_1-C_2|}\le C_b\theta .
\]
Take $C_b\ge1$ and first require $C_b\theta\le1$, so $|U|\le2$. For each $|\zeta'|\le L+1$, the slab over $B'_2(\zeta')$ lies in $\mathcal Q_{2L}$. Lemma~\ref{reg}\textup{(i)} bounds $\nabla U$ in $C^{0,\alpha}$ over $B'_{3/2}(\zeta')$ up to both faces. The formulas in Lemma~\ref{scal} bound $\nabla q$ in the same norm there, uniformly in the center.

Parametrize the vertical segments over $B'_{3/2}(\zeta')$ by $\Phi(y',s)=(y',\beta_2(y')+s\sigma(y'))$, $0\le s\le1$. Its derivative and that of its inverse are uniformly bounded in $C^{0,\alpha}$ by \eqref{scalegeom} and \eqref{betasc}. Thus $Z=z\circ\Phi$ satisfies $|Z|\le a$ and $[\nabla Z]_{C^{0,\alpha}}\le C$. At each $(\zeta',s)$ take a difference of length $0<h\le1/2$ in a coordinate direction, choosing its sign to remain in the cylinder. Integration gives the pointwise bound below. Taking $h=a^{1/(1+\alpha)}/2$ and transforming back yields the gradient estimate.
\begin{equation}\label{gradsmall}
|\partial_j Z(\zeta',s)|\le \tfrac{2a}{h}+Ch^\alpha ,\qquad \|\nabla z\|_{L^\infty(\mathcal Q_{L+1})} \le C(C_b\theta)^{\alpha/(1+\alpha)}.
\end{equation}
Choose $\theta$ so that the gradient bound is at most $1/4$. Since $1/2\le q_n\le2$ and $|D'q|\le C\sqrt{\delta_0}$ throughout the slab, \eqref{Xibd} follows for small $R$.

All segments $\Xi_t$ now lie in a fixed compact convex subset of $\R^n\setminus\{0\}$. By \eqref{strbd}, $A$ is uniformly elliptic there, and $H\in C^3$ gives a uniform Lipschitz bound for $A$. The patch estimates for $\nabla U$ and $\nabla q$ yield the stated $C^{0,\alpha}$ bound for $M$ on $\overline{\mathcal Q_2}$ by a finite covering. Finally,
\[
\mathcal A_H(\nabla U)-\mathcal A_H(\nabla q) =M\nabla z=\frac{\delta_0}{C_1-C_2}M\nabla\widehat E.
\]
Taking weak divergences gives \eqref{fm}, and \eqref{qeq} gives the bound for $f$ in \eqref{chcf}.
\end{proof}

\subsection{Energy iteration in the neck}

We return to the physical length scale in the adapted coordinates. Set
\[
\Omega_s(x_0')=\{x:|x'-x_0'|<s,\ g_2(x')<x_n<g_1(x')\},\qquad L_0=\delta_0L=\ell\sqrt{\delta_0}.
\]
The map $y\mapsto (x_0'+\delta_0y',\delta_0y_n)$ takes $\mathcal Q_{s/\delta_0}$ onto $\Omega_s(x_0')$. By \eqref{scalegeom}, $\delta_0/2\le\delta(x')\le 2\delta_0$ throughout $\Omega_{L_0}(x_0')$. The iteration uses the actual potential difference $C_1-C_2$ and is independent of the asymptotics in \eqref{Expd}.

\begin{lemma}
Under the hypotheses of Lemma~\ref{ndeg}, the first bound holds for every $2\delta_0\le r\le L_0/2$. The second is its rescaled form at $r=2\delta_0$.
\begin{equation}\label{energyall}
\int_{\Omega_r(x_0')}\Bigl(|\nabla_x E|^2+\frac{|E|^2}{\delta_0^2}\Bigr)\dd x \le C |C_1{-}C_2|^2\delta_0 r^{n-1},\quad \|\widehat E\|_{L^2(\mathcal Q_2)}+ \|\nabla_y\widehat E\|_{L^2(\mathcal Q_2)}\le C|C_1{-}C_2|.
\end{equation}
\end{lemma}

\begin{proof}
Write $d_\eps=C_1-C_2$ and put $M_0(x)=M(y)$ at corresponding points. Since $\nabla_x E=\nabla_y\widehat E$, the equation in \eqref{fm} becomes
\begin{equation}\label{physlin}
\Div_x(M_0\nabla_x E)=f_0,\qquad f_0(x)=\frac{f(y)}{\delta_0} =-d_\eps\delta_0^{p-2}\Div_x\mathcal A_H(\nabla_x v).
\end{equation}
Thus \eqref{chcf} gives
\[
\lambda_0 I\le M_0\le\Lambda_0 I,\qquad |f_0|\le \frac{C|d_\eps|}{\delta_0} \quad\text{in }\Omega_{L_0}(x_0').
\]
The mixed terms in $f_0$ have this order because both $q_{in}$ and $A_{in}(\nabla q)$ are $O(\sqrt{\delta_0})$ by \eqref{betasc} and \eqref{estih}. Following the local energy argument in \cite[Lemma~4.4]{LZZ}, let
\[
\mathcal E(s)=\int_{\Omega_s(x_0')}|\nabla_x E|^2\,\dd x .
\]
We first bound the energy at radius $L_0$. By the gradient bound in \eqref{gradsmall} and $z=(\delta_0/d_\eps)\widehat E$,
\[
|\nabla_x E|=\frac{|d_\eps|}{\delta_0}|\nabla_y z| \le \frac{C|d_\eps|}{\delta_0} \qquad\text{in }\Omega_{L_0}(x_0').
\]
Since $|\Omega_s(x_0')|\le C\delta_0 s^{n-1}$ for $s\le L_0$,
\begin{equation}\label{initenergy}
\mathcal E(L_0)\le C|d_\eps|^2\delta_0^{-1}L_0^{n-1} \le C|d_\eps|^2\delta_0^{(n-3)/2}.
\end{equation}

For $0<t<s\le L_0$ choose $0\le\eta=\eta(x')\le1$ supported in $B'_s(x_0')$, equal to one on $B'_t(x_0')$, with $|\nabla\eta|\le C/(s-t)$. The preceding gradient bound gives $E\in W^{1,2}(\Omega_s(x_0'))$ for fixed $\eps>0$, also when $p<2$. Since $E$ vanishes on both graph faces, we may test \eqref{physlin} with $\eta^2 E$. With all derivatives now in $x$ and all integrals over $\Omega_s(x_0')$, this gives
\begin{equation}\label{testneck}
\int\eta^2 M_0\nabla E\cdot\nabla E =-2\int\eta E M_0\nabla E\cdot\nabla\eta-\int f_0\eta^2 E .
\end{equation}
The zero traces and the independence of $\eta$ from $x_n$ give two vertical Poincar\'e inequalities,
\[
\int |E|^2\le C\delta_0^2\mathcal E(s),\qquad \int\eta^2 |E|^2\le C\delta_0^2\int\eta^2|\partial_n E|^2 .
\]
The first controls the cutoff term in \eqref{testneck}, and the second supplies a factor $\delta_0$ against the source. More precisely, Young's inequality gives
\[
2\left|\int\!\eta E M_0\nabla E\cdot\nabla\eta\right| \le \tfrac{\lambda_0}{4}\int\!\eta^2|\nabla E|^2+ \frac{C\delta_0^2}{(s-t)^2}\mathcal E(s),\quad \left|\int\! f_0\eta^2 E\right| \le\tfrac{\lambda_0}{4}\int\!\eta^2|\nabla E|^2+ C\delta_0^2\int\!\eta^2|f_0|^2 .
\]
In the last term the factor $\delta_0^2$ cancels the square of the inverse thickness in the bound for $f_0$. Consequently,
\begin{equation}\label{enitr}
\mathcal E(t)\le\frac{C_0\delta_0^2}{(s-t)^2}\mathcal E(s) + C|d_\eps|^2\delta_0 s^{n-1}.
\end{equation}

Choose $K\ge1$ with $C_0/K^2\le1/2$. For $2\delta_0\le r\le L_0/2$ set
\[
t_j=r+jK\delta_0,\qquad N=\left\lfloor\frac{L_0}{2K\delta_0}\right\rfloor .
\]
Then $t_N\le L_0$ and $N\ge c\,\delta_0^{-1/2}$ after decreasing $R$ with $\ell$ and $K$ fixed. Applying \eqref{enitr} to the pairs $(t_j,t_{j+1})$, $0\le j<N$, and using $\mathcal E(t_N)\le\mathcal E(L_0)$ yields
\[
\mathcal E(r)\le 2^{-N}\mathcal E(L_0) +C|d_\eps|^2\delta_0\sum_{j=0}^{N-1}2^{-j}(r+(j+1)K\delta_0)^{n-1}.
\]
Since $r\ge2\delta_0$, the sum is at most $Cr^{n-1}$. By \eqref{initenergy},
\[
2^{-N}\mathcal E(L_0)\le C|d_\eps|^2e^{-c/\sqrt{\delta_0}}\delta_0^{(n-3)/2} \le C|d_\eps|^2\delta_0^n .
\]
Thus $\mathcal E(r)\le C|d_\eps|^2\delta_0 r^{n-1}$. Vertical Poincar\'e gives the $|E|^2$ term in \eqref{energyall}. Taking $r=2\delta_0$ and using the Jacobian $\delta_0^n$ in \eqref{scaledE}, we obtain
\[
\int_{\mathcal Q_2}\big(|\nabla_y\widehat E|^2+|\widehat E|^2\big)\,\dd y =\delta_0^{-n}\int_{\Omega_{2\delta_0}(x_0')} \left(|\nabla_x E|^2+\frac{|E|^2}{\delta_0^2}\right)\,\dd x \le C|d_\eps|^2 .
\]
Taking square roots gives the second bound in \eqref{energyall}.
\end{proof}

\begin{proof}[Proof of Theorem~\ref{sharp}]
Set $d_\eps=C_1-C_2$. Suppose first that $\delta_0\le\theta|d_\eps|$. By \eqref{fm} and \eqref{chcf} the rescaled equation is uniformly elliptic on $\mathcal Q_2$ with a uniform $C^{0,\alpha}$ bound on $M$. The energy iteration gives the $L^2$ bound for $\widehat E$ in \eqref{energyall}. Since $\widehat E$ vanishes on both faces, we can use this bound and the estimate for $f$ in the linear gradient estimate \eqref{lin} of Lemma~\ref{reg}\textup{(ii)} to obtain
\[
\|\nabla_y\widehat E\|_{L^\infty(\mathcal Q_1)} \le C\big(\|\widehat E\|_{L^2(\mathcal Q_{\frac{3}{2}})} +\|f\|_{C^{0,\alpha}(\overline{\mathcal Q_{\frac{3}{2}}})}\big) \le C|d_\eps| .
\]
At $y_0=(0',x_{0n}/\delta_0)\in\mathcal Q_1$ this gives the second estimate in \eqref{errq} by \eqref{scaledE}. If $\delta_0>\theta|d_\eps|$, including $d_\eps=0$, \eqref{qbd} gives $|\nabla_x E(x_0)|\le C(1+\theta^{-1})$. The two bounds and $|d_\eps|\le\osc_{\partial D}\varphi$ give the first estimate in \eqref{errq}.
\end{proof}

\subsection{The gradient expansion in the original coordinates}

We restore the original coordinates $x$ and norm $H$, with $y=Tx$ as in \eqref{shear}.

\begin{proof}[Proof of Theorem~\ref{main}]
Set $\widetilde E(y)=\widetilde u(y)-C_2-(C_1-C_2)\widehat v(y)$. By \eqref{prof}, $E(x)=\widetilde E(Tx)$ and $\nabla_x E(x)=T^{\mathsf T}\nabla_y\widetilde E(Tx)$. Since $T$ is fixed, both estimates in \eqref{errq} carry over to the original coordinates, with the condition in the second now written as $\delta((Tx)')\le\theta|C_1-C_2|$. Theorem~\ref{Dju} gives the asserted asymptotics of $C_1-C_2$.
\end{proof}

\begin{proof}[Proof of Corollary~\ref{maxg}]
Put $\rho=|y'|$ and $\zeta=\nabla h_2-\widehat v\nabla(h_1+h_2)$. Then $|\zeta|\le C\rho$ and
\[
\nabla_xv=\frac{T^{\mathsf T}(\zeta,1)}{\delta(y')} =\frac{(\zeta,1-b\cdot\zeta)}{\delta(y')}.
\]
Since $\nabla_{\xi'}\widetilde H(e_n)=0$, we have $\widetilde H(\zeta,1)\le c_H+C\rho^2$. Thus \eqref{h12} gives
\begin{equation}\label{profilemax}
H(\nabla v)\le\frac{c_H+C\rho^2}{c_H\eps+\kappa\rho^2}\le\frac1\eps,\qquad |\nabla v|\le\frac{1+C\rho}{c_H\eps+\kappa\rho^2}\le\frac1{c_H\eps}+C .
\end{equation}
The last bound follows by completing the square in $Cc_H\eps\rho-\kappa\rho^2$. At $y'=0$ the two magnitudes are exactly $1/\eps$ and $1/(c_H\eps)$. Theorem~\ref{main}, the bound on $|C_1-C_2|$ and the uniform bound in \eqref{bconv} now give \eqref{maxid}. Substitution of \eqref{Expd} gives the three leading orders since $\eps/\kap(\eps)\to0$.
\end{proof}

\begin{proof}[Proof of Theorem~\ref{pexp}]
Write $x=(x',z)$ and let the two boundary graphs underlying \eqref{pprof} be
\begin{equation}\label{pgr}
\bar g_1=\frac{c_H\eps}2+h_1^0\left(x'-\frac{\eps a'}{2}\right),\qquad \bar g_2=-\frac{c_H\eps}2-h_2^0\left(x'+\frac{\eps a'}{2}\right).
\end{equation}
Abbreviate $\Delta=\bar\delta(x')$. Then $C^{-1}(\eps+|x'|^2)\le\Delta\le C(\eps+|x'|^2)$, $|\nabla\bar g_i|\le C\sqrt \Delta$ and $|D^2\bar g_i|\le C$ by \eqref{h1h14} and the shifts in \eqref{pgr}. Choose $R$ so that Theorem~\ref{main} holds on $\Omega_{2R}$. Since $|bz|\le C(\eps+R^2)$ and $1-b\cdot\nabla\bar g_i\ge1/2$ near contact, $\bar\Omega_R\subset\Omega_{2R}$ for small $R$ and $\eps\le R^2$.

For $x\in\bar\Omega_R$, set $\tau_i=g_i(x'-bz)-z$. The oblique line through $x$ meets the two faces at $(x'+b\tau_i,z+\tau_i)$. Hence
\[
\tau_i=\bar g_i(x'+b\tau_i)-z,\qquad (1-P_i)\tau_i=\bar g_i(x')-z,\qquad P_i=\int_0^1 b\cdot\nabla\bar g_i(x'+t b\tau_i)\,dt .
\]
The first two identities give $|\nabla\tau_i|\le C$ and $|\tau_i|\le2\Delta$. With $\beta_i=b\cdot\nabla\bar g_i(x')$ we obtain
\[
|P_i-\beta_i|\le C\Delta,\qquad |P_i|+|\beta_i|\le C\sqrt \Delta,\qquad |\nabla P_i|+|\nabla\beta_i|\le C .
\]
Put $P=(1-\bar v)P_2+\bar v P_1$. Substitution of $\tau_i$ into $v=-\tau_2/(\tau_1-\tau_2)$ gives the exact identities
\begin{equation}\label{pthk}
\delta(x'-bz)=\tau_1-\tau_2 =\frac{\Delta(1-P)}{(1-P_1)(1-P_2)},\quad v-\psi=\bar v(1-\bar v) \Big(\frac{P_2-P_1}{1-P}-(\beta_2-\beta_1)\Big).
\end{equation}
Thus $C^{-1}\Delta\le\delta(x'-bz)\le C\Delta$. Since $|\nabla\bar v|\le C/\Delta$, we have $|\nabla P|\le C/\sqrt \Delta$. The expression in parentheses in \eqref{pthk} is $O(\Delta)$ and has bounded gradient, using $|P_2-P_1||\nabla P|\le C$. This proves \eqref{pper}. Finally, $|\nabla_{x'}\bar v|\le C/\sqrt \Delta$ gives $|\nabla_{x'}(\psi-\bar v)|\le C$. The identity $\partial_z\psi=(1-(b\cdot\nabla\bar\delta(x'))(1-2\bar v))/\Delta$ gives the normal term in \eqref{pcomp}. Both error estimates follow from
\[
\nabla u=(C_1-C_2)\nabla\psi+(C_1-C_2)\nabla(v-\psi)+\nabla E
\]
by \eqref{pper} and Theorem~\ref{main}. Indeed, \eqref{pthk} gives $\delta((Tx)')=\delta(x'-bz)\le C_*\Delta$. Taking $\theta'=\theta/C_*$ ensures $\delta((Tx)')\le\theta|C_1-C_2|$ whenever $\Delta\le\theta'|C_1-C_2|$.
\end{proof}

\begin{proof}[Proof of Corollary \ref{wulff}]
Since $H$ is even, $\mathcal W_H$ is centrally symmetric. The points $a$ and $-a$ belong to $\partial\mathcal W_H$ and have outward Euclidean normals $e_n$ and $-e_n$, respectively. Thus $D_1^0\subset\{x_n\ge0\}$, $D_2^0\subset\{x_n\le0\}$, and the two inclusions touch only at the origin. After translating $-a$ to the origin, write the lower boundary of $\mathcal W_H$ as $x_n=q(x')$, with $q(0)=0$ and $Dq(0)=0$. Central symmetry gives the upper graph $x_n=-q(-x')$ after translating $a$ to the origin. The duality identity in \cite{bcs} gives $\nabla H^\circ(a)=e_n/c_H$. Differentiating $H^\circ(a+(x',-q(-x')))=1$ twice at $x'=0$ and rescaling the two graphs give
\[
D^2q(0)=c_HD^2H^\circ(a)\big|_{e_n^\perp}=\mathsf G_{\mathcal W}>0 ,\qquad h_1^0(x')=r_1q\left(\frac{x'}{r_1}\right),\qquad h_2^0(x')=r_2q\left(-\frac{x'}{r_2}\right),
\]
so that \( D^2h_i^0(0)=\frac1{r_i}\mathsf{G}_{\mathcal W}. \) This proves \eqref{wulff-G}. The remaining assertions follow by substituting \eqref{wulff-G} into Theorem~\ref{main} and Corollary~\ref{maxg}.
\end{proof}

\begin{remark}\label{pcorr}
For $b\ne0$ the error of vertical interpolation satisfies
\[
\|\nabla u-(C_1-C_2)\nabla\bar v\|_{L^\infty(\bar\Omega_R)}
=\frac{|C_1-C_2|}{\sqrt\eps}
\left(\sqrt{\frac{b^{\mathsf T}\mathsf G b}{2c_H}}+O(\eps^{\gamma/2})\right)+O(1).
\]
By \eqref{pcomp} and $\sup_{x_n}|1-2\bar v|=1$ on each vertical segment, the left side equals
\[
|C_1-C_2|\sup_{|x'|<R}\frac{|b\cdot\nabla\bar\delta(x')|}{\bar\delta(x')}+O(1).
\]
Put $r=(\eps+|x'|^2)^{1/2}$ and $\Delta_0=c_H\eps+\tfrac12(x')^{\mathsf T}\mathsf G x'$. Taylor expansion in \eqref{pprof}, including the shifts of order $\eps$, gives
\[
\bar\delta=\Delta_0+O(r^{2+\gamma}),\qquad
\nabla\bar\delta=\mathsf G x'+O(r^{1+\gamma}).
\]
Since $\bar\delta$ and $\Delta_0$ are both comparable to $r^2$, we obtain uniformly for $|x'|<R$
\[
\sqrt\eps\left|\frac{b\cdot\nabla\bar\delta}{\bar\delta}
-\frac{b^{\mathsf T}\mathsf G x'}{\Delta_0}\right|
\le C\sqrt\eps\,r^{\gamma-1}\le C\eps^{\gamma/2}.
\]
By Cauchy--Schwarz in the $\mathsf G$ inner product,
\[
\sup_{|x'|<R}\frac{\sqrt\eps\,|b^{\mathsf T}\mathsf G x'|}{\Delta_0}
=\sqrt{\frac{b^{\mathsf T}\mathsf G b}{2c_H}},
\qquad
\text{with equality at }x'=\sqrt{\frac{2c_H\eps}{b^{\mathsf T}\mathsf G b}}\,b
\]
for small $\eps$. For $\varphi=x_n$, \eqref{dasy} and Corollary~\ref{peakexample} show that $|C_1-C_2|/\sqrt\eps$ diverges for $p\le p_c$ and is comparable to $\eps^{(p-n)/(2(p-1))}$ for $p>p_c$. Thus the error diverges precisely for $1<p<n$. For $p\ge n$ it is bounded for every fixed datum by \eqref{dasy}. If $b=0$, then $\psi=\bar v=v$.
\end{remark}

\section{Peak selection and transfer}\label{sec5}

To prove Theorem~\ref{peak} we resolve the field on the scale $|y'|=O(\eps)$, finer than the $O(\sqrt\eps)$ scale of the leading profile. We then prove blow-up under a fixed affine voltage and derive the uniform estimates in $p$ that locate the transition in Corollary~\ref{peakexample}. Throughout this section $c=c_H$.

\subsection{The first curvature correction}

Assume $|C_1-C_2|/\eps\to\infty$ as in Theorem~\ref{peak}. Set
\[
y=Tx=\eps(w,s),\qquad t=\frac12+\frac{s}{c},\qquad s_i^\eps(w)=(-1)^{i+1}\left(\frac c2+\frac{h_i(\eps w)}{\eps}\right).
\]
The two faces tend to $t=t_i$, where $t_1=1$ and $t_2=0$. Define
\[
\mathcal Q_{\eps,M}=\{(w,s): |w|<M,\ s_2^\eps(w)<s<s_1^\eps(w)\}, \qquad U_\eps(w,s)=\frac{\widetilde u(\eps w,\eps s)-C_2}{C_1-C_2}.
\]
In the first correction to $U_\eps$, the boundary data determine the quadratic term in $w$ and the equation determines the cubic in $t$. With $A(t)=\mathsf G_2-t\mathsf G$, set
\begin{equation}\label{peakpoly}
S(w,s)=\frac{w^{\mathsf T}A(t)w}{2c}+Z(t),\qquad Z''(t)=-k_2+(k_1+k_2)t,\qquad Z(0)=Z(1)=0 .
\end{equation}
In particular, with $a_i$ as in \eqref{peakcoef},
\[
Z(t)=a_2t-\frac{k_2}{2}t^2+\frac{k_1+k_2}{6}t^3,\qquad
Z'(t_i)=a_i\quad(i=1,2).
\]
\begin{lemma}\label{peaklocal}
Under the hypotheses of Theorem~\ref{peak}, let $W_\eps=(U_\eps-t)/\eps$. For some $\alpha\in(0,\gamma)$ and each fixed $M>0$,
\begin{equation}\label{peakerror}
\|W_\eps-S\|_{C^{2,\alpha}(\overline{\mathcal Q_{\eps,M}})} \le C_M\eps^\gamma
\end{equation}
for all sufficiently small $\eps$.
\end{lemma}

\begin{proof}
All derivatives in this proof are taken in $(w,s)$ unless otherwise indicated. Set $d_\eps=C_1-C_2$, $R_\eps=\eps^{-\gamma/2}$ and $r=|w|$. On $\mathcal Q_{\eps,R_\eps}$ we have
\[
\frac{\delta(\eps w)}{\eps}=c+O(\eps r^2)=c+o(1).
\]
In fact $\eps R_\eps\to0$ and $\eps R_\eps^2=\eps^{1-\gamma}\to0$. Since $\eps/|d_\eps|\to0$, the whole cylinder lies in the region $\delta(\eps w)\le\theta|d_\eps|$ for small $\eps$. The pointwise bound in \eqref{errq} gives an error at most $C\eps$ after multiplying the gradient by $\eps/d_\eps$. By Theorem~\ref{main} and \eqref{prof},
\[
\nabla U_\eps =\eps\nabla_y\widehat v(\eps w,\eps s)+O(\eps) =\frac{e_n}{c}+O\big(\eps(1+r^2)\big).
\]
Indeed, the tangential part of $\eps\nabla_y\widehat v$ is $O(\eps r)$ and its last component is $\eps/\delta(\eps w)$. Integration from the lower face and the exact traces
\begin{equation}\label{peaktraces}
W_\eps(w,s_i^\eps(w))=(-1)^i\frac{h_i(\eps w)}{c\eps^2}
\end{equation}
give $|W_\eps|+|\nabla W_\eps|\le C(1+r^2)$.

Homogeneity and oddness of the flux give $\Div\widetilde{\mathcal A}_H(\nabla U_\eps)=0$ for either sign of $d_\eps$. The gradients lie in a fixed ball about $e_n/c$ disjoint from zero. Put $B=D\widetilde{\mathcal A}_H(e_n/c)$. Thus the matrices $M_\eps=D\widetilde{\mathcal A}_H(\nabla U_\eps)$ are uniformly elliptic and
\[
|M_\eps-B|\le C\eps(1+r^2).
\]
For an interior ball and a sufficiently small translation $h e_j$, the difference quotient of $U_\eps$ solves a homogeneous divergence form equation with coefficient
\[
\int_0^1 D\widetilde{\mathcal A}_H \big((1-\tau)\nabla U_\eps(\cdot)+\tau\nabla U_\eps(\cdot+h e_j)\big)\,\dd\tau .
\]
For fixed $\eps$ these coefficients have uniform ellipticity and $C^{0,\alpha}$ bounds on smaller balls, independently of $h$, by the gradient bound away from zero and interior $C^{1,\alpha}$ regularity. The quotients are bounded by the supremum of $|\nabla U_\eps|$ there. Interior divergence form estimates \cite[Chapter~8]{c-23} and passage to the limit give $U_\eps\in C^{2,\alpha}_{\rm loc}$. Since $t$ is affine, the equation can now be written as $M_\eps:D^2 W_\eps=0$.

Since $D^2H(e_n)e_n=0$ and $T^{\mathsf T}e_n=e_n$, we have
\[
D^2\widetilde H(e_n)=T D^2H(e_n)T^{\mathsf T} =\begin{pmatrix}\mathsf L&0\\0&0\end{pmatrix}.
\]
Homogeneity and \eqref{adid} therefore give
\[
B=D^2\bigl(\tfrac{\widetilde H^p}{p}\bigr)\left(\tfrac{e_n}{c}\right) =\begin{pmatrix}c\mathsf L&0\\0&(p-1)c^2\end{pmatrix}, \qquad \frac{c}{B_{nn}}\tr(B'\mathsf G_i)=\frac{\mathcal H_i}{p-1}=k_i,
\]
where $B'$ is the tangential block.
Since $A'(t)=-\mathsf G$ and $\partial_s t=1/c$,
direct differentiation of \eqref{peakpoly} gives
\[
D^2S=
\begin{pmatrix}
\displaystyle\frac{A(t)}{c}
& \displaystyle-\frac{\mathsf Gw}{c^2}\\[2mm]
\displaystyle-\frac{w^{\mathsf T}\mathsf G}{c^2}
& \displaystyle\frac{Z''(t)}{c^2}
\end{pmatrix}.
\]
It follows from \eqref{peakcoef} and \eqref{peakpoly} that
\[
\begin{aligned}
B:D^2S
=\frac{\operatorname{tr}(B'A(t))}{c}
+\frac{B_{nn}}{c^2}Z''(t)
=\mathcal H_2-t(\mathcal H_1+\mathcal H_2)
+(p-1)Z''(t)=0.
\end{aligned}
\]
Moreover, $|D^2S|\leq C(1+r)$ in $\mathcal Q_{\eps,R_\eps}$.
Consequently, $V_\varepsilon=W_\varepsilon-S$ satisfies
\begin{equation}\label{peakres}
M_\eps:D^2V_\eps=(B-M_\eps):D^2S,\qquad |(B-M_\eps):D^2S|\le C\eps(1+r)^3.
\end{equation}
Write $t_i^\eps(w)=1/2+s_i^\eps(w)/c$. Then $|t_i^\eps-t_i|\le C\eps r^2$. On the $i$th face the quadratic part of \eqref{peaktraces} cancels $w^{\mathsf T}A(t_i)w/(2c)$ because $A(t_i)=(-1)^i\mathsf G_i$. The remaining terms are the Taylor error in $h_i$, the change from $A(t_i)$ to $A(t_i^\eps)$, and $Z(t_i^\eps)-Z(t_i)$. Hence
\[
|V_\eps|\le C\big(\eps^\gamma r^{2+\gamma}+\eps r^2(1+r^2)\big) \le C\eps^\gamma(1+r^2)^2 .
\]
The last bound holds on $r=R_\eps$ as well, since $|V_\eps|\le C(1+r^2)$ and $\eps^\gamma R_\eps^2=1$.

To control the effect of the lateral boundary, let $l=c+2$, so $|s|\le l-1$ for small $\eps$. For fixed large $K$ and some $\kappa_0>0$ we have
\[
\Psi(w,s)=(K^2+r^2)^2(l^2-s^2),\qquad M_\eps:D^2\Psi\le-\kappa_0(K^2+r^2)^2.
\]
Indeed, after division by $(K^2+r^2)^2$, the $ss$ derivative of $\Psi$ is $-2$, the mixed derivatives are $O(K^{-1})$ and the tangential second derivatives are $O(K^{-2})$. The bound follows by uniform ellipticity. Since $\eps(1+r)^3\le C\eps^\gamma(K^2+r^2)^2$, one constant $C_*$ suffices to give
\[
M_\eps:D^2(C_*\eps^\gamma\Psi\pm V_\eps)\le0 \quad\text{in }\mathcal Q_{\eps,R_\eps},\qquad C_*\eps^\gamma\Psi\pm V_\eps\ge0 \quad\text{on }\partial\mathcal Q_{\eps,R_\eps}.
\]
The minimum principle therefore gives
\begin{equation}\label{peakzeroth}
\|V_\eps\|_{L^\infty(\mathcal Q_{\eps,M})}\le C_M\eps^\gamma
\end{equation}
for every fixed $M$.

We next prove the derivative bounds with constants independent of the moving faces. For each fixed $M$, $U_\eps=t+\eps W_\eps$ is uniformly bounded on $\mathcal Q_{\eps,M+2+2c}$. After dividing lengths by $c$, the thickness tends uniformly to one. Applying Lemma~\ref{reg}\textup{(i)} on overlapping patches of tangential radius $2c$ in the unscaled $(w,s)$ variables gives a uniform $C^{0,\alpha}$ bound for $\nabla U_\eps$ and hence for $M_\eps$ on $\overline{\mathcal Q_{\eps,M+2}}$. For every fixed $a>0$,
\[
\left\|\frac{h_i(\eps\,\cdot)}{\eps^2} -\frac12(\,\cdot\,)^{\mathsf T}\mathsf G_i(\,\cdot\,) \right\|_{C^{2,\gamma}(\overline{B'_a})}\le C_a\eps^\gamma.
\]
Indeed the second derivative of the difference is $D^2 h_i(\eps\,\cdot)-D^2 h_i(0)$, whose supremum and $\gamma$-H\"older seminorm are both $O_a(\eps^\gamma)$. The function and its gradient vanish at zero. Consequently $\|t_i^\eps-t_i\|_{C^{2,\gamma}(\overline{B'_a})}\le C_a\eps$. For $X_i(w)=X(w,s_i^\eps(w))$, the trace identity \eqref{peaktraces} and the same cancellation as above give
\[
\|(W_\eps)_i\|_{C^{2,\gamma}(\overline{B'_a})}\le C_a,\qquad \|(V_\eps)_i\|_{C^{2,\gamma}(\overline{B'_a})}\le C_a\eps^\gamma .
\]

For fixed $\eps$, local $C^{2,\alpha}$ regularity of $W_\eps$ up to either face follows by multiplying by a smooth cutoff supported in a patch meeting only that face. The resulting equation has right-hand side
$2M_\eps\nabla\eta\cdot\nabla W_\eps+W_\eps M_\eps:D^2\eta$ for cutoff $\eta$. This is $C^{0,\alpha}$, and the boundary values are $C^{2,\alpha}$. On a $C^{2,\gamma}$ subdomain coinciding locally with the face, Dirichlet solvability and uniqueness identify $\eta W_\eps$ with the classical solution \cite[Chapter~6]{c-23}.

The maps $(w,s)\mapsto(w,(-1)^i(s-s_i^\eps(w)))$ and their inverses have uniformly bounded $C^{2,\gamma}$ norms on fixed patches. The faces stay a positive distance apart. Flattening therefore preserves uniform ellipticity and gives uniform $C^{0,\alpha}$ bounds for both the second- and first-order coefficients. We use interior and boundary Schauder estimates \cite[Chapter~6]{c-23} only on patches away from the lateral boundary. For $a=M,M+1$, writing $\|\,\cdot\,\|_{k,\alpha;a}$ for the $C^{k,\alpha}$ norm on $\overline{\mathcal Q_{\eps,a}}$, we obtain
\begin{equation}\label{movingest}
\|X\|_{2,\alpha;a}\le C_M\Big( \|X\|_{L^\infty(\mathcal Q_{\eps,a+1})} +\|M_\eps:D^2X\|_{0,\alpha;a+1} +\sum_{i=1}^2\|X_i\|_{C^{2,\alpha}(\overline{B'_{a+1}})}\Big).
\end{equation}
Apply \eqref{movingest} first to $W_\eps$ with $a=M+1$. Its equation is homogeneous, so $\|W_\eps\|_{2,\alpha;M+1}\le C_M$. Since $\nabla U_\eps=e_n/c+\eps\nabla W_\eps$, the local Lipschitz bound for $D\widetilde{\mathcal A}_H$ gives
\[
\|M_\eps-B\|_{0,\alpha;M+1} \le C_M\eps\|\nabla W_\eps\|_{0,\alpha;M+1}\le C_M\eps .
\]
The right side of \eqref{peakres} is thus $O_M(\eps)$ in $C^{0,\alpha}$. Applying \eqref{movingest} to $V_\eps$ with $a=M$ and using \eqref{peakzeroth} and the trace bounds yields
$\|V_\eps\|_{2,\alpha;M}\le C_M(\eps^\gamma+\eps)$. This proves \eqref{peakerror}.
\end{proof}

\subsection{Peak values and locations}

\begin{proof}[Proof of Theorem~\ref{peak}]
Write $d_\eps=C_1-C_2$. We localize the maxima over $\overline\Omega$ and over each $\partial D_i^\eps$ separately. Outside the part of the neck where $\delta(y')\le\theta|d_\eps|$, both fields are uniformly bounded. This follows from \eqref{bconv} away from the neck and from Theorem~\ref{main} and $|\nabla v|\le C/\delta(y')$ in the rest of the neck. At the point with $y'=0$ on either face, the two magnitudes divided by $|d_\eps|$ are $1/\eps+O(1)$ and $1/(c\eps)+O(1)$, respectively. Thus all maxima lie where the stronger remainder bound of Theorem~\ref{main} applies. At a maximum, with $\rho=|y'|$, the bounds \eqref{profilemax} give, respectively,
\[
\frac1\eps-C\le\frac{c+C\rho^2}{c\eps+k\rho^2}, \qquad \frac1{c\eps}-C\le\frac{1+C\rho}{c\eps+k\rho^2}
\]
for some $k>0$. Multiplying by the positive denominators and absorbing $C\eps\rho^2$ on the left yields $\rho^2\le C\eps^2$ for the Finsler maximum and $\rho^2\le C(\eps^2+\eps\rho)$ for the Euclidean maximum. In either case $\rho\le C\eps$.

Choose $M$ so large that all rescaled maximizers and the points $w_i$ lie in $|w|<M-1$. In $\overline{\mathcal Q_{\eps,M}}$ we have
\[
\frac{\nabla_xu}{d_\eps}=\frac{e_n}{c\eps}+T^{\mathsf T}\nabla W_\eps .
\]
By Lemma~\ref{peaklocal}, Taylor expansion of the two norms at $e_n/c$ gives
\begin{equation}\label{peakprofiles}
\begin{aligned}
 \frac{H(\nabla_xu)}{|d_\eps|}-\frac1\eps
 &= f_H(w,t)+O_M(\eps^\gamma),&
 f_H(w,t)&=Z'(t)-\frac{w^{\mathsf T}\mathsf G w}{2c},\\
 \frac{|\nabla_xu|}{|d_\eps|}-\frac1{c\eps}
 &= f_E(w,t)+O_M(\eps^\gamma),&
 f_E(w,t)&=\frac{f_H(w,t)}c-\frac{b^{\mathsf T}A(t)w}{c}.
\end{aligned}
\end{equation}
To see that the errors are $O_M(\eps^\gamma)$ also in $C^1$, let $N$ denote either norm, $\xi_0=e_n/c$ and $P_\eps=T^{\mathsf T}\nabla W_\eps$. Then
\[
\frac{N(\xi_0+\eps P_\eps)-N(\xi_0)}{\eps} =\int_0^1 DN(\xi_0+\tau\eps P_\eps)\cdot P_\eps\,\dd\tau .
\]
Replacing $DN(\xi_0+\tau\eps P_\eps)$ by $DN(\xi_0)$ costs $O_M(\eps)$ in $C^1$ by the uniform $C^1$ bound on $P_\eps$. Replacing $P_\eps$ by $T^{\mathsf T}\nabla S$ then costs $O_M(\eps^\gamma)$ by \eqref{peakerror}. The two first variations are $c\,\partial_s S$ and $\partial_s S-b\cdot\nabla_w S$ by \eqref{shear}.

For fixed $t$ put $w_E(t)=-c\mathsf G^{-1}A(t)b$. Completing the square gives
\[
\begin{aligned}
 f_H(w,t)&=F_H(t)-\frac{w^{\mathsf T}\mathsf G w}{2c},&
 F_H(t)&=Z'(t),\\
 f_E(w,t)&=F_E(t)-\frac{(w-w_E(t))^{\mathsf T}\mathsf G(w-w_E(t))}{2c^2},&
 F_E(t)&=\frac{Z'(t)}c+\frac12 b^{\mathsf T}A(t)\mathsf G^{-1}A(t)b .
\end{aligned}
\]
Thus $f_H\le F_H$ and $f_E\le F_E$ on every cross-section, even if the unconstrained optimizer lies outside it. By \eqref{peakpoly},
\[
 F_H''=k_1+k_2>0,\qquad F_E''=\frac{k_1+k_2}{c}+b^{\mathsf T}\mathsf G b>0.
\]
Here $k_1+k_2=\tr(\mathsf L\mathsf G)/(p-1)>0$ since $\mathsf L$ and $\mathsf G$ are positive definite. At $t=t_i$ we have $w_E(t_i)=w_i$, $F_H(t_i)=a_i$ and $F_E(t_i)=m_i$.

On $\overline{\mathcal Q_{\eps,M}}$ we have $-C_M\eps\le t\le1+C_M\eps$. Each strictly convex function $F_H,F_E$ attains its maximum on this enlarged interval at an endpoint. The enlargement changes the maximum by at most $C_M\eps$. Conversely, evaluating \eqref{peakprofiles} on the actual $i$th face at $w=0$ and $w=w_i$, respectively, gives lower bounds $a_i-O_M(\eps^\gamma)$ and $m_i-O_M(\eps^\gamma)$ for the two corrected peaks. For the matching upper bounds on $\partial D_i^\eps$, every maximizer there has $|w|<M-1$ by localization. On this part of the face, $t=t_i^\eps(w)=t_i+O_M(\eps)$. Thus $f_H(w,t)\le a_i+O_M(\eps)$ and $f_E(w,t)\le m_i+O_M(\eps)$. This proves both \eqref{peakexp} and the two expansions on each inclusion.

Consider now any sequence of rescaled global maximizers. The localization already proved gives a convergent subsequence with limiting height in $[0,1]$. Equality in the limiting upper bound forces both the quadratic penalty to vanish and the height to be a maximizing endpoint. Thus the possible limits are $(0,t_i)$ with $a_i=\max_j a_j$ and $(w_i,t_i)$ with $m_i=\max_j m_j$, respectively.

At each such pair the partial derivative in $t$ is the derivative of the corresponding maximum function, since the $w$-gradient vanishes. In fact,
\[
F_H'(t_i)=(-1)^{i+1}k_i,\qquad F_E'(t_i)=(-1)^{i+1}\left(\frac{k_i}{c}+b^{\mathsf T}\mathsf G_i b\right).
\]
At a maximizing right endpoint the derivative is strictly positive, and at a maximizing left endpoint it is strictly negative. Indeed, strict convexity places the chord slope strictly between the endpoint derivatives, including when both endpoint values agree. By the $C^1$ estimate in \eqref{peakprofiles}, the actual derivative has the same sign near each candidate pair. An interior maximum there is impossible. The opposite face stays a positive distance away, so every maximum lies on a qualifying face for all sufficiently small $\eps$.

Let $P_\eps^*$ denote either left side of \eqref{peakprofiles}, as a function of $(w,t)$, and let $f$ be the corresponding polynomial. Recall that $t_i^\eps(w)=1/2+s_i^\eps(w)/c$. At a maximizing point on the $i$th face, $w$ lies strictly inside $B'_M$. Differentiating along that face gives
\[
0=D_wP_\eps^*(w,t_i^\eps(w)) +\partial_tP_\eps^*(w,t_i^\eps(w))D_wt_i^\eps(w) =D_w f(w,t_i)+O_M(\eps^\gamma),
\]
since $\|t_i^\eps-t_i\|_{C^1(\overline{B'_M})}\le C_M\eps$. The respective gradients are $-\mathsf G w/c$ and $-\mathsf G(w-w_i)/c^2$. Positive definiteness of $\mathsf G$ and $(Tx)'=\eps w$ give both location estimates.
\end{proof}

\subsection{Peak transfer at fixed geometry}

\begin{proof}[Proof of Corollary~\ref{peakexample}]
In the adapted coordinates the boundary datum is $y_n$. Write $\widetilde u_0=u_0\circ T^{-1}$ and, for a constant $V$, put
\[
z=\widetilde u_0-V-y_n,\qquad J=\widetilde{\mathcal A}_H(\nabla\widetilde u_0) -\widetilde{\mathcal A}_H(e_n),\qquad \chi_h(\tau)=\min\left\{1,\tfrac{\max\{\tau,0\}}{h}\right\},\quad h>0 .
\]
We have $z=-V$ on $\partial\widetilde D$ and $J\cdot\nabla z\ge0$ by strict monotonicity. First, $U_1<U_2$ is impossible. Otherwise choose $U_1<V<U_2$ and $0<h<U_2-V$. Then $\chi_h(z)$ equals zero throughout $\widetilde D_1^0$ and one throughout $\widetilde D_2^0$. Hence $\chi_h(z)-\chi_h(-V)$ is an admissible variation of the touching minimizer. The constant vector $\widetilde{\mathcal A}_H(e_n)$ integrates to zero against its gradient, so
\[
0=\int_{\widetilde D}\chi_h'(z)J\cdot\nabla z\,dy.
\]
Strict monotonicity gives $\nabla z=0$ almost everywhere on $\{0<z<h\}$. Thus $\nabla\chi_h(z)=0$ almost everywhere in $\widetilde D$, contrary to its distinct values in the two inclusions.

Suppose now that $U_1=U_2=V$. Denote by $F_i$ the flux of $\widetilde u_0$ out of $\widetilde D_i^0$ into the matrix. By Theorem~\ref{limv}, $F_1+F_2=0$. We may assume $\mathsf G_2\ne0$ since $\mathsf G>0$. Indeed, replacing $\widetilde u_0(y)$ by $-\widetilde u_0(-y)$ on the reflected domain interchanges the inclusions and replaces $F_1$ by $-F_2=F_1$. The part of $\partial\widetilde D_2^0$ in $\{y_n=0\}$ has surface measure zero. For any point $(y',0)$ of this set, the segment to the origin lies in the same supporting plane on the boundary by convexity. Thus $h_2(\tau y')=0$ for small $\tau>0$, so $y'\in\ker\mathsf G_2$.

Testing $\Div J=0$ in $\widetilde\Omega^0$ against $\chi_h(z)-\chi_h(-V)$ gives, with $\nu$ pointing from the lower inclusion into the matrix,
\[
\int_{\widetilde\Omega^0}\chi_h'(z)J\cdot\nabla z\,dy=-\int_{\partial\widetilde D_2^0}\chi_h(-y_n)J\cdot\nu\dd S .
\]
Indeed, for fixed $h$ we first excise the neck $|y'|<r$ near contact. By \eqref{decay} applied to $\widetilde u_0-V$, $J$ stays bounded there, so the lateral integral vanishes as $r\downarrow0$. The constant vector in $J$ has zero flux through each closed surface. Thus the term containing $\chi_h(-V)$ cancels by $F_1+F_2=0$. On both inclusions $z=-y_n$, so $\chi_h(z)$ vanishes on the upper one and tends to one almost everywhere on the lower one as $h\downarrow0$. Dominated convergence therefore gives
\begin{equation}\label{peakflux}
\lim_{h\downarrow0} \int_{\widetilde\Omega^0}\chi_h'(z)J\cdot\nabla z\,dy =-F_2=F_1 .
\end{equation}

The limit in \eqref{peakflux} is strictly positive. As the contact point is approached in the neck, \eqref{decay} gives $J\cdot\nabla z\to c^p$ and $\partial_{y_n}z\to-1$. Since $\mathsf G_2\ne0$, we can choose a closed ball $K\subset\R^{n-1}$ of positive radius arbitrarily close to the origin such that $\min_K h_2>0$ and
\[
J\cdot\nabla z\ge \tfrac12 c^p(-\partial_{y_n}z)>0 \qquad\text{for } y'\in K,\quad -h_2(y')<y_n<h_1(y').
\]
For $0<h<\min_K h_2$, the endpoint values of $z$ are $h_2(y')>h$ below and $-h_1(y')\le0$ above. Thus on each such segment
\[
\int_{-h_2(y')}^{h_1(y')}\chi_h'(z)(-\partial_{y_n}z)\,dy_n=1 .
\]
The integrand in \eqref{peakflux} is nonnegative almost everywhere, so $F_1\ge c^p|K|/2>0$. For $p\ge p_c$ the potentials coincide by Proposition~\ref{thr}, whence $\mathsf F_0=F_1>0$ by Lemma~\ref{shgeo}. For $1<p<p_c$ equality of the potentials would contradict the individual zero-flux conditions, so $U_1>U_2$. In either case Theorem~\ref{main} gives $|C_1-C_2|/\eps\to\infty$.

Let $i$ and $j$ be as in the statement. Then $\Delta\mathcal H\,Q_b<0$. By \eqref{peakfaces} and \eqref{switchindex},
\[
a_i-a_j=\frac{\mathcal H_i-\mathcal H_j}{2(p-1)}>0,\qquad m_i-m_j=\frac{|Q_b|(p_*-p)}{2(p-1)} .
\]
Theorem~\ref{peak} gives the assertions for each fixed $p$, with the permissible gap depending on $p$.

Let $p$ vary in a compact interval $\mathcal I\subset(1,\infty)$ containing $p_*$ in its interior. Write $u_{\eps,p}$ for the solution in the original coordinates and $d_\eps(p)=C_1(\eps,p)-C_2(\eps,p)$ for its potential difference. Set
\[
M_k(\eps,p)=\max_{\partial D_k^\eps}|\nabla u_{\eps,p}|\quad(k=1,2),\qquad \mathcal D_\eps(p)=M_i(\eps,p)-M_j(\eps,p).
\]
Lemma~\ref{struc} gives uniform bounds in \eqref{strbd}. For $g_p(t)=t^{p-1}$ we have $g_p(1)=1$ and
\[
0<\min\mathcal I-1\le \frac{t g_p'(t)}{g_p(t)}=p-1\le\max\mathcal I-1 .
\]
Thus the local regularity estimates used in the proofs of Lemma~\ref{reg}\textup{(i)} and Theorem~\ref{conv} are uniform in $p\in\mathcal I$ \cite{Toik84,Lie88}. For fixed $\eps>0$, \eqref{maxb} and a finite covering give a uniform $C^{1,\alpha}(\overline{\Omega^\eps})$ bound for some $\alpha>0$. If $p_\ell\to p$ in $\mathcal I$, every $C^1$ limit solves \eqref{prob} at $p$ by joint continuity of the flux, including at zero. Uniqueness gives $C^1$ convergence and continuity of $\mathcal D_\eps$.

Away from the neck, fixed boundary patches give gradient bounds independent of both $p$ and $\eps$. In particular, $M_r$ in the proof of Theorem~\ref{barr} is uniform in $p$. The ellipticity and Lipschitz bounds for $P_H$ on the unit sphere and the factor $1/(p-1)$ in \eqref{criticalint} are uniform on $\mathcal I$. Thus \eqref{bcomp} and \eqref{qbd} have common constants. We claim that
\[
\inf_{p\in\mathcal I}\frac{|d_\eps(p)|}{\eps}\longrightarrow\infty .
\]
Otherwise, for some $\eps_\ell\to0$ and $p_\ell\to p_\infty$ in $\mathcal I$ we have $|d_{\eps_\ell}(p_\ell)|\le C\eps_\ell$. Since $\delta\ge c\eps_\ell$, \eqref{qbd} gives a uniform gradient bound also in the neck. The constant extensions are bounded in $W^{1,\infty}(D)$ and hence, along a subsequence, converge uniformly on $\overline D$ to some $u_*\in W^{1,\infty}(D)$ with trace $x_n$. Each compact subset of $D_k^0$ eventually lies in $D_k^{\eps_\ell}$, so $u_*$ is constant on each inclusion, with equal values by continuity at contact.

Local estimates give $C^1$ convergence on compact subsets of $\Omega^0$ and, after translation by $(-1)^{k+1}\eps_\ell\nabla H(e_n)/2$, up to compact subsets of $\partial D_k^0\setminus\{0\}$. Thus $u_*$ solves the equation at $p_\infty$. Translations preserve the normal and surface measure, so dominated convergence gives zero flux on each inclusion. By Lemma~\ref{shgeo} and Theorem~\ref{limv}, $u_*$ is the touching minimizer. This contradicts $U_1>U_2$ if $p_\infty<p_c$ and $\mathsf F_0>0$ otherwise.

We can now take all constants in the facewise expansions uniform on $\mathcal I$. The common exponent and bounds in \eqref{hold} permit a single $\theta$ in \eqref{gradsmall}. On the fixed compact set of gradient segments in \eqref{Xibd}, $D\mathcal A_H$ has uniform ellipticity and Lipschitz bounds. Thus \eqref{chcf}, \eqref{enitr} and \eqref{lin} give \eqref{errq} uniformly. By the claim, $\delta(\eps w)\le\theta|d_\eps(p)|$ for $|w|\le\eps^{-\gamma/2}$ and all sufficiently small $\eps$. Hence $\nabla U_\eps$ stays in a fixed ball about $e_n/c$ disjoint from zero. The polynomial coefficients of $S$ are bounded on $\mathcal I$ and the faces are independent of $p$, so the barrier yielding \eqref{peakzeroth} and both applications of \eqref{movingest} give \eqref{peakerror} uniformly.

Localization by \eqref{profilemax} gives a common bound on $|w|$ for global and facewise maximizers. On this set \eqref{peakprofiles} is uniform in $C^1$. If interior global Euclidean maximizers existed along $\eps_\ell\to0$, we could take $p_\ell\to p_\infty$ and extract a limiting maximizer as in Theorem~\ref{peak}. The limit must be $(w_k,t_k)$ for a maximizing endpoint of $F_E$ at $p_\infty$. There $\partial_t f_E=F_E^\prime(t_k)\ne0$ even if both endpoints maximize $F_E$, contradicting interior stationarity. Thus every global Euclidean maximizer lies on an inclusion. Subtracting the two facewise expansions gives
\[
\frac{\mathcal D_\eps(p)}{|d_\eps(p)|}
=\frac{|Q_b|(p_*-p)}{2(p-1)}+O_{\mathcal I}(\eps^\gamma).
\]
For small $\eps$, $\mathcal D_\eps$ has opposite signs at the endpoints of $\mathcal I$. By continuity it has a zero in $\mathcal I$. At every such zero $p_\eps$, both inclusions attain the global maximum and $|p_\eps-p_*|\le C_{\mathcal I}\eps^\gamma$.

We finish by realizing any prescribed transition exponent. For $n\ge3$, $b\ne0$ and $p_*>1$, let $e=b/|b|$ and choose a unit vector $f\in\R^{n-1}$ orthogonal to $e$. Fix $0<\eta<1/2$ and set
\[
q=\frac{e^{\mathsf T}\mathsf L e+c(p_*-1)|b|^2}{f^{\mathsf T}\mathsf L f}, \qquad \mathsf G_1=I+\eta(qff^{\mathsf T}-ee^{\mathsf T}),\qquad \mathsf G_2=I .
\]
Since $\mathsf L>0$, we have $q>0$ and $\mathsf G_i\ge I/2$. In adapted coordinates take $\widetilde D=B_5(0)$ and
\[
\widetilde D_i^0= \{y:(y')^{\mathsf T}\mathsf G_i y'+(y_n-(-1)^{i+1})^2<1\}, \qquad i=1,2.
\]
Their closures lie in $\{|y'|\le\sqrt2,\ |y_n|\le2\}$ and meet only at the origin. The facing graphs have $h_i(y')=1-\sqrt{1-(y')^{\mathsf T}\mathsf G_i y'}$, so $D^2h_i(0)=\mathsf G_i$. The inverse images under $T$ are ellipsoids satisfying \eqref{h1h14}. Both $T$ and the translations in \eqref{fam} are independent of $p$. By construction,
\[
\Delta\mathcal H=\eta(q f^{\mathsf T}\mathsf L f-e^{\mathsf T}\mathsf L e) =\eta c(p_*-1)|b|^2,\qquad Q_b=-\eta |b|^2 .
\]
Thus \eqref{peakfaces} gives, for every $p>1$,
\[
a_1-a_2=\frac{\eta c |b|^2(p_*-1)}{2(p-1)}>0,\qquad m_1-m_2=\frac{\eta |b|^2(p_*-p)}{2(p-1)} .
\]
This realizes $p_*$ with $i=1$. For $1<p<p_*$ the two peaks on the first face are separated by a distance of order $\eps$, since $\mathsf G_1 b=(1-\eta)b\ne0$ in \eqref{physicalpeaks}.
\end{proof}

\subsection{Dependence on the anisotropy}

\begin{remark}\label{wulffpeak}
For two Wulff inclusions the first correction to the normalized Finsler peak is independent of the norm. Differentiating $\nabla H^\circ(\nabla H(\xi))=\xi/H(\xi)$ at $e_n$ in tangential directions and taking tangential components gives $\mathsf G_{\mathcal W}\mathsf L=I$. By the proof of Corollary~\ref{wulff}, $\mathsf G_i=\mathsf G_{\mathcal W}/r_i$, so
\[
a_i=\frac{n-1}{6(p-1)} \left(\frac{2}{r_i}-\frac1{r_{3-i}}\right),\qquad m_i=\frac{a_i}{c_H}+\frac{b^{\mathsf T}\mathsf G_{\mathcal W}b}{2\rho r_i^2}, \qquad \rho=r_1^{-1}+r_2^{-1}.
\]
Thus, if $r_1\ne r_2$ and $|C_1-C_2|/\eps\to\infty$, both maxima occur on the smaller inclusion for all sufficiently small gaps. If $i$ indexes this inclusion, then $w_i=(-1)^{i+1}c_H b/(\rho r_i)$ by \eqref{peakcoef}. Hence \eqref{physicalpeaks} gives
\[
|x_E-x_H|=\frac{c_H|b|}{\rho r_i}\eps+O(\eps^{1+\gamma})
\]
for any choice of the two maximizers. In particular, their sets are disjoint if $b\ne0$.
\end{remark}

\begin{remark}\label{localnorm}
The two curvature comparisons in \eqref{peakfaces} involve different tangential Hessians. In the Euclidean comparison, differentiation of $H^p/p$ at $e_n$ gives
\[
m_1-m_2= \frac{\tr\!\big(D^2_{\xi'\xi'}\bigl(\tfrac{H^p}{p}\bigr)(e_n)\,\Delta\mathsf G\big)} {2(p-1)c_H^p}, \qquad \frac{D^2_{\xi'\xi'}\bigl(\tfrac{H^p}{p}\bigr)(e_n)}{c_H^{p-1}} =\mathsf L+(p-1)c_H b b^{\mathsf T}.
\]
The second summand accounts for the change of face as $p$ varies.

More generally, for fixed inclusions all coefficients in \eqref{peakcoef} depend only on $H$ and its first two derivatives at $e_n$. To see the geometric meaning of this dependence, put
\[
Q_H=D^2\bigl(\tfrac{H^2}{2}\bigr)(e_n),\qquad H_0(\xi)=(\xi^{\mathsf T}Q_H\xi)^{1/2}.
\]
By \eqref{Hass}, $H_0$ is an ellipsoidal norm. Euler's identity gives $Q_H e_n=c_H\nabla H(e_n)$ and $e_n^{\mathsf T}Q_H e_n=c_H^2$. Thus $H_0^2$ and $H^2$ agree through second order at $e_n$, and so do $H_0$ and $H$. They give the same translations in \eqref{fam} and, whenever both fields diverge, the same normalized peak and location coefficients in Theorem~\ref{peak}. Each expansion uses the potential difference for its own norm, which is determined by the global problem.
\end{remark}

\noindent{\bf Acknowledgments.} H. Li was partially supported by the National Natural Science Foundation of China (Grant No.~12471191). P. Zhang was partially supported by the National Natural Science Foundation of China (Grant No.~12601369), the Postdoctoral Fellowship Program of CPSF (Grant No.~GZB20260750), the China Postdoctoral Science Foundation (Grant No.~2025M783092), and the Open Project Program of the Key Laboratory of Mathematics and Complex Systems, Beijing Normal University (Grant No.~K202601).

\section*{Declarations}

\noindent{\bf Data availability.} This is theoretical research, and no data was used or generated.

\noindent{\bf Conflict of interest.} The authors declare that they have no conflict of interest.

\noindent{\bf Declaration of AI use.} During the preparation of this work, the authors used generative AI tools to improve the English and mathematical exposition, and help check references. They then reviewed and edited all the content and take full responsibility for the statements, proofs, and references.

\end{document}